\documentclass[english]{article}
\usepackage[a4paper, total={7in, 10in}]{geometry}

\usepackage{comment}

\usepackage{amsmath}
\usepackage{amssymb}
\usepackage{amsthm}
\usepackage{mathtools}
\usepackage{enumitem}
\usepackage{relsize}
\usepackage{breqn}
\usepackage{caption}
\usepackage{subcaption}

\DeclareRobustCommand{\stirling}{\genfrac[]{0pt}{}}
\DeclareRobustCommand{\sstirling}{\genfrac\{\}{0pt}{}}

\newcommand{\xoverline}[1]{\mkern 1.5mu\overline{\mkern-1.5mu#1\mkern-1.5mu}\mkern 1.5mu}
\newcommand{\xunderline}[1]{\mkern 1.5mu\underline{\mkern-1.5mu#1\mkern-1.5mu}\mkern 1.5mu}

\usepackage[square,numbers,sort&compress]{natbib}
\usepackage{xcolor}
\usepackage[colorlinks=true, allcolors=blue!75!black]{hyperref}
\usepackage{tensor}

\makeatletter
\newtheorem*{rep@theorem}{\rep@title}
\newcommand{\newreptheorem}[2]{%
\newenvironment{rep#1}[1]{%
 \def\rep@title{#2 \ref*{##1}}%
 \begin{rep@theorem}}%
 {\end{rep@theorem}}}
\makeatother

\theoremstyle{definition}
\newtheorem{theorem}{Theorem}
\newreptheorem{theorem}{Theorem}
\newtheorem{corollary}{Corollary}
\newreptheorem{corollary}{Corollary}
\newtheorem{prop}{Proposition}
\newreptheorem{prop}{Proposition}

\title{\bf The canonical statistics of \\non-interacting bosons} 
\author{
Tommaso~Antonelli\thanks{Email: t.antonelli@sussex.ac.uk}\\\\
{\em Department of Physics and Astronomy, University of Sussex}\\ 
{\em Brighton, BN1 9QH, United Kingdom}
}
\date{}

\begin{document}

\maketitle

\vspace{2.5cm}

\begin{abstract}
The bosonic grand-canonical partition function for non-interacting bosons famously gives rise to the Bose-Einstein statistics, whereas the canonical partition function has been historically less studied, due to its greater combinatorial complexity. In this work we extensively study the canonical statistics of non-interacting bosons, and give several exact formulas for the partition function of the system, in terms of special functions and matrix determinants, some of which lead to novel recursion relations that allow efficient computations of it. The web of equations satisfied by these representations further allows us to obtain simple expressions for the occupancy numbers and to describe in a simple and coherent picture all the relevant physical features of bosons, as well as obtaining  perturbative corrections from the grand-canonical system. Moreover, we highlight the connections of this system to mathematical questions of combinatorics, Lie algebras representation theory and $q$-calculus.

\end{abstract}
\newpage

\section{Introduction}

The Bose-Einstein statistics is one of the most important results in statistical mechanics

\begin{equation}
\label{eq:grand_canonical_stat}
  \langle n_k\rangle=\frac{g_k}{e^{\beta(E_k-\mu)}-1},
\end{equation}
and it can be derived from the formalism of the grand-canonical ensemble. This statistics describes a system of non-interacting bosons in a thermal and chemical bath, as described by an inverse temperature $\beta\equiv1/(k_B T)$ and a chemical potential $\mu$. These bosons occupy $L$ energy levels $\textbf{E}\equiv(E_1,\dots E_L)$ with degeneracies $\textbf{g}\equiv(g_1,\dots g_L)$.

Much less is known about the corresponding canonical statistics, where the number of particles $N$ is fixed. If we define the Boltzmann factors $\textbf{z}\equiv(z_1,\dots z_L)\equiv(e^{-\beta E_1},\dots e^{-\beta E_L})$, the canonical system can be seen to be described by a partition function

\begin{equation}
\label{eq:initial_part_func}
  \mathcal{Z}\left(N;\,\textbf{g}; \,\textbf{z}\right)\equiv\sum_{\substack{n_1,\,\dots\,n_{L}\geq0\\n_1+\cdots+n_{L}=N}}\ \prod_{i=1}^{L}\binom{n_i+g_i-1}{n_i}\,z_i^{n_i}.
\end{equation}
From the partition function, the occupation numbers can be calculated via

\begin{equation}
  \langle n_k\rangle\equiv\frac{1}{\mathcal{Z}\left(N;\,\textbf{g}; \,\textbf{z}\right)}\sum_{\substack{n_1,\,\dots\,n_{L}\geq0\\n_1+\cdots+n_{L}=N}}\,n_k\ \prod_{i=1}^{L} \binom{n_i+g_i-1}{n_i}\,z_i^{n_i}=\frac{1}{\mathcal{Z}\left(N;\,\textbf{g}; \,\textbf{z}\right)}\,z_k\frac{\partial}{\partial z_k}\mathcal{Z}\left(N;\,\textbf{g}; \,\textbf{z}\right).
\end{equation}
The main algebraic problem with the partition function in Eq.~\eqref{eq:initial_part_func} is the presence of the sum over all occupation numbers subject to the constraint that $N$ is fixed, which makes computations quite difficult. 

Probably, the most common way to deal with this sum is via the Darwin-Fowler method (see e.g.~\cite{Muller_Stat}), which defines an auxiliary partition function with the help of a selector variable $\omega$:

\begin{equation}
  \tilde{\mathcal{Z}}\left(\omega;\,\textbf{g}; \,\textbf{z}\right)\equiv\sum_{N=0}^\infty \mathcal{Z}\left(N;\,\textbf{g}; \,\textbf{z}\right) \,\omega^N
\end{equation}
and in this way the sum can be expanded and one obtains 
\begin{equation}
\begin{split}
  \tilde{\mathcal{Z}}\left(\omega;\,\textbf{g}; \,\textbf{z}\right)&=\sum_{N=0}^\infty \omega^N\left[\sum_{\substack{n_1,\,\dots\,n_{L}\geq0\\n_1+\cdots+n_{L}=N}}\ \prod_{i=1}^{L}\binom{n_i+g_i-1}{n_i}\,z_i^{n_i}\right]=\sum_{n_1=0}^\infty \dots \sum_{n_L=0}^\infty \ \prod_{i=1}^{L}\binom{n_i+g_i-1}{n_i}\,\omega^{n_i}\,z_i^{n_i}\\
  &=\prod_{i=1}^L\frac{1}{(1-\omega \,z_i)^{g_i}}.
\end{split}
\end{equation}
Then the canonical partition function of $N$ particles can be obtained as the coefficient of $\omega^N$ in this auxiliary partition function, and can be extracted for example with methods of complex analysis:
\begin{equation}
  \mathcal{Z}\left(N;\,\textbf{g}; \,\textbf{z}\right)=\frac{1}{N!}\left(\frac{d}{d\omega}\right)^N\tilde{\mathcal{Z}}\left(\omega;\,\textbf{g}; \,\textbf{z}\right) \biggr|_{\omega=0}=\frac{1}{2\pi i}\oint_\gamma \frac{\tilde{\mathcal{Z}}\left(\omega;\,\textbf{g}; \,\textbf{z}\right)}{\omega^{N+1}}d\omega.
\end{equation}
The grand-canonical partition function really uses the same algebraic trick, where one identifies $\omega$ with $e^{\beta\mu}$, and then evaluates the occupation number of the auxiliary partition function $\tilde{\mathcal{Z}}\left(e^{\beta\mu};\,\textbf{g}; \,\textbf{z}\right)$, to give rise to Eq.~\eqref{eq:grand_canonical_stat}.

We will now give a brief summary of the main results of the present work, without going into the details. In this work we describe an alternative approach to interpret the canonical partition function of non-interacting bosons in Eq.~\eqref{eq:initial_part_func}. We will employ the Lauricella $F_D$ functions to express $\mathcal{Z}\left(N;\,\textbf{g}; \,\textbf{z}\right)$, and we will see how this representation can explore and simplify the analysis of many of the distinguishing features of this system, due to the intricate and rich web of equations obeyed by these special functions. In Sec.~\ref{sec:partition_func} we present the main theorems of the paper, where the partition functions is written in terms of the Lauricella $F_D$ functions with a certain combination of parameters. The first theorem is 
\begin{reptheorem}{thm:partition_function_1}
The canonical partition function of the system can be expressed in the following form
\begin{equation}
\begin{split}
  \mathcal{Z}\left(N;\,\textbf{g}; \,\textbf{z}\right)&=\lim_{\varepsilon\to0}\, \binom{N-1-\varepsilon}{N}\, F_D^{(L)}(-N;\,\textbf{g};\,-N+1+\varepsilon;\,\textbf{z})\\
  &=\lim_{\varepsilon\to0}\, \binom{N-1-\varepsilon}{N}\ F_D^{(L)}\hspace{-0.8mm}\left(1+\varepsilon;\,\textbf{g};\,-N+1+\varepsilon;\,\frac{\textbf{z}}{\textbf{z}-1}\right)\prod(1-\textbf{z})^{-\textbf{g}}.
\end{split}
\end{equation}
\end{reptheorem}

\noindent This theorem is basically a slight rewriting of Eq.~\eqref{eq:initial_part_func}, which simplifies the subsequent analysis of the system. The main novelty of the present work is instead the second theorem
\begin{reptheorem}{thm:partition_function_2}
The canonical partition function of the system can be expressed in the following form
\begin{equation}
\begin{split}
  \mathcal{Z}\left(N;\,\textbf{g}; \,\textbf{z}\right)&=\lim_{\varepsilon\to0}\ \sum_{i=1}^L\binom{N+g_i-1}{N}\, F_D^{(L-1)}\hspace{-0.8mm}\left(-N+\varepsilon;\,\textbf{g}_{(i)};\,-N-g_i+1+\varepsilon;\,\textbf{z}_{(i)}\right) z_i^N\\
  &=\sum_{i=1}^L \binom{N+g_i-1}{N}\, F_D^{(L-1)}\hspace{-0.8mm}\left(-g_i+1;\,\textbf{g}_{(i)};\,-N-g_i+1;\,\frac{\textbf{z}_{(i)}}{\textbf{z}_{(i)}-1}\right)\left[\prod(1-\textbf{z}_{(i)})^{-\textbf{g}_{(i)}}\right] z_i^N,
\end{split}
\end{equation}
where $\textbf{g}_{(i)}\equiv\left(g_1,\,\dots\,\widehat{g_i},\,\dots\, g_{L}\right),$ and $\textbf{z}_{(i)}\equiv\left(z_1/z_i,\,\dots\,\widehat{z_i/z_i},\,\dots\,z_L/z_i\right)$. 
    
\end{reptheorem}

These two different theorems are in a way ``dual'' to each other. The precise way to understand this duality is explored in Sec.~\ref{sec:alternative_reps}, where these two theorems produce two novel recursion relations to calculate efficiently the partition function. These recursive formulas are captured in the following proposition, where the partition function is defined in terms of the iteratively-defined function $D_m^{(n)}$

\begin{repprop}{prop:iterative_formulas}

We have the following iterative formulas to calculate the partition functions
\begin{equation}
  \mathcal{Z}(N;\,\textbf{g};\,\textbf{z})=D_{N}^{(L+1)}(\tilde{\textbf{g}}_0;\,-\tilde{\textbf{z}}),
\end{equation}
and 
\begin{equation}
  \mathcal{Z}(N;\,\textbf{g};\,\textbf{z})=\sum_{i=1}^L\,D_{g_i-1}^{(L)}\hspace{-0.8mm}\left(\tilde{\textbf{g}}_{(i),0};\,-1/\tilde{\textbf{z}}_{(i)}\right)\,\prod \tilde{\textbf{z}}_{(i)}^{-\tilde{\textbf{g}}_{(i),0}}.
\end{equation} 

\end{repprop}
\noindent The function $D_m^{(n)}$ can be calculated with $\mathcal{O}(nm+m^2)$ operations, hence we can either set $m=N$ or $m=g_i-1$ for all the energy levels, depending on which is most convenient. In this way, for example, systems with high number of particles $N$ can be easily calculated if the number of energy levels, weighted with their degeneracy, is small, and viceversa. 

Another way to understand this duality is given by the following proposition, where the partition function is calculated in terms of the determimant of a generalized Vandermonde matrix $M_\alpha$

\begin{repprop}{prop:matrix_det}

We can recast the partition function as the matrix determinant 
\begin{equation}
  \mathcal{Z}(N;\,\textbf{g};\,\textbf{z})=\det\hspace{-0.8mm}\left(M_N\,M_0^{-1}\right)=\frac{\det(M_N)}{\det(M_0)}=\frac{\det(M_N)}{\prod\limits_{1\leq i<j\leq L}(z_j-z_i)^{g_i\,g_j}}.
\end{equation}

\end{repprop}
\noindent This formulation of the partition function comes from recognizing that Eq.~\eqref{eq:initial_part_func} describes a Schur polynomial, and applying the Weyl character formula. In practice, the bosonic canonical partition function is proportional to the character of a certain highest weight irreducible representation of the Lie algebra $\mathfrak{sl}(L,\mathbb{C})$. In this context, the Weyl character formula serves the purpose of trasforming a sum over the weights of the representation, as in Eq.~\eqref{eq:initial_part_func}, into a sum over the elements of the Weyl group of the Lie algebra, which is the determinant of the matrix $M_\alpha$, establishing two dual formulas with the same result.

In Sec.~\ref{sec:corr_funcs} we explore the correlation functions of the theory, and the central result is
\begin{repprop}
{prop:occupation_numbers}

The occupation numbers can be calculated as
\begin{equation}
  \langle n_k\rangle=g_k\ \frac{z_k\,\mathcal{Z}(N-1;\,\textbf{g}^{+1}_{k};\,\textbf{z})}{\mathcal{Z}(N;\,\textbf{g};\,\textbf{z})}=g_k\left( \frac{\mathcal{Z}(N;\,\textbf{g}^{+1}_{k};\,\textbf{z})}{\mathcal{Z}(N;\,\textbf{g};\,\textbf{z})}-1\right).
\end{equation}
where $\textbf{g}^{+1}_{k}=(g_1,\dots g_k+1,\dots g_L)$. 

\end{repprop}
\noindent This is a simple formula for the occupation numbers of the energy levels in terms of ratios of partition functions with different parameters (as already explored in \cite{PhysRevResearch.2.043206}). We also present simple formulas for the variance of the energy levels, as well as higher order correlation functions.

In Sec.~\ref{sec:limits}  we explore some physical limits of the statistics. Probably the most interesting one is the limit of many particles $N\to\infty$, as follows
\begin{repprop}{prop:many_particles}
If we suppose that the energy levels are ordered as $E_1<E_2<\cdots<E_L$, then we have that
\begin{equation}
  \lim_{N\to\infty}\langle n_1\rangle\sim N,
\end{equation}
\begin{equation}
  \lim_{N\to\infty}\langle n_k\rangle=\frac{g_k}{e^{\beta(E_k-E_1)}-1},\quad \forall k>1.
\end{equation}

\end{repprop}
\noindent Intuitively speaking, in the many particles limit, the ground state acts as a reservoir of particles, and the excited levels follow the Bose-Einstein statistics, where the chemical potential $\mu$ is the energy of the ground state $E_1$.

We also manage to calculate the perturbative corrections to the Bose-Eistein statistics for finite values of $N$. The simplest contribution happens when the ground state is degenerate, i.e.~$g_1>1$, and we obtain a very simple $1/N$ correction term in the statistics of the excited energy levels
\begin{repcorollary}{cor:first_corr}
If the degeneracy of the ground state is $g_1>1$, there is a non-vanishing $1/N$ correction to the Bose-Einstein statistics that takes the form
\begin{equation}
  \lim_{N\to\infty}\langle n_k\rangle\sim\frac{g_k}{e^{\beta(E_k-E_1)}-1}\left(1+\frac{g_1-1}{e^{\beta(E_1-E_k)}-1} \,\frac{1}{N}\right),\quad \forall k>1.
\end{equation}
\end{repcorollary}

In Sec.~\ref{sec:limits} we also analyze the high temperature limit, where we obtain the equipartition of energy. More interestingly, in the low temperature limit, we obtain Bose-Einstein condensation, and we find the appearance of a numerical coefficient in front of the statistics that again captures the degeneracy of the ground state $g_1$ for finite $N$
\begin{repprop}
{prop:low_temp}
If we suppose that the energy levels are ordered as $E_1<E_2<\cdots<E_L$, then we have that
\begin{equation}
  \lim_{\beta\to\infty}\langle n_1\rangle=N,
\end{equation}
\begin{equation}
    \lim_{\beta\to\infty}\langle n_k\rangle\sim g_k\,\frac{N}{N+g_1-1}\,e^{-\beta(E_k-E_1)},\quad \forall k>1.
\end{equation}

\end{repprop}

Finally, in Sec.~\ref{sec:harm_osc} we apply our ideas to a simple example of a 1D harmonic trap, where the formalism of $q$-calculus comes out naturally. Here we have an infinite number of equispaced energy levels, with spacing $\Delta E$, and we can define $q\equiv e^{-\beta \,\Delta E}$. In this setting we find some simple formulas for the occupation numbers of this system 
\begin{repprop}{prop:harm_osc}
We can express the occupation numbers of the system as
\begin{equation}
  \langle n_k\rangle=\sum_{i=0}^{N-1} \frac{(q;q)_N}{(q;q)_i}\,q^{k(N-i)},
\end{equation}
or alternatively as 
\begin{equation}
  \langle n_k\rangle=\frac{1}{(q^{N+1};q)_\infty}\left[(1;q)_{-k}\ q^{Nk}\left(N+k-\sum_{i=0}^\infty\frac{q^{i+k+1}}{1-q^{i+k+1}}\right)-\sum_{\substack{i=0\\i\neq k}}^\infty \frac{(-1)^i \,q^{\binom{i}{2}}\,q^{i(N+1)}}{(q;q)_i\ (1-q^{i-k})}\right].
\end{equation}    
\end{repprop}

\section{The canonical partition function of bosons}

\label{sec:partition_func}

As anticipated in the previous section, in this setup we have a finite number of energy levels $\textbf{E}\equiv(E_1,\dots E_L)$ with degeneracies $\textbf{g}\equiv(g_1,\dots g_L)$ and we populate them with $N$ non-interacting bosonic particles. The parameters $N$ and $g_i$ are integers, such that $N\geq0$ and $g_i\geq1$. If the system is in a heat bath at temperature $T$, we can define $\beta\equiv1/(k_{\rm B}\,T)$ and introduce the Boltzmann factors $\textbf{z}\equiv(z_1,\dots z_L)\equiv(e^{-\beta E_1},\dots e^{-\beta E_L})$. Then, the partition function of this system depends on $\beta$ and $\textbf{E}$ only through the combination $\textbf{z}$, and it can be written as 
\begin{equation}
\label{eq:def_partition_function_1}
  \mathcal{Z}\left(N;\,\textbf{g}; \,\textbf{z}\right)\equiv\sum_{\substack{n_1,\,\dots\,n_{L}\geq0\\n_1+\cdots+n_{L}=N}}\ \prod_{i=1}^{L}\binom{n_i+g_i-1}{n_i}\,z_i^{n_i}.
\end{equation}
The binomial coefficient $\binom{n_i+g_i-1}{n_i}$ comes in because it is the microcanonical partition function of $n_i$ bosons in $g_i$ levels of the same energy. Here, we are using a notation to emphasize the functional dependence of the partition function on its various parameters, which will become handy in the subsequent discussions.

For an alternative way to write the partition function, we can introduce the energy levels
\begin{equation}
\label{eq:definition_of_energies}
  (E_1',\dots E'_{L'})\equiv(\underset{g_1}{\underbrace{E_1,\ .\,.\,.\  E_1}},\ \underset{g_2}{\underbrace{E_2,\ .\,.\,.\  E_2}},\ \dots\ \underset{g_L}{\underbrace{E_L,\ .\,.\,.\  E_L}}),\quad L'\equiv g_1+\dots+g_L,
\end{equation}
and the Boltzmann factors $z_i'\equiv e^{-\beta E_i'}$, which then enable us to calculate the partition function by the sum
\begin{equation}
\label{eq:def_partition_function_2}
  \mathcal{Z}\left(N;\,\textbf{g}; \,\textbf{z}\right)=\sum_{\substack{n_1,\,\dots\,n_{L'}\geq0\\n_1+\cdots+n_{L'}=N}}\ \prod_{i=1}^{L'}\,z'_i{}^{n_i}.
\end{equation}


In order to study the canonical partition function, it is useful to introduce the Lauricella hypergeometric series $F_D$ (see \cite{Lauricella1893,CARLSON1963452}):
\begin{equation}
  F_D^{(n)}(a;\,b_1,\dots b_n;\,c;\,x_1,\dots x_n)\equiv\sum_{k_1=0}^\infty\dots\sum_{k_n=0}^\infty\frac{a^{\xoverline{k_1+\cdots+k_n}}\,b_1^{\xoverline{k_1}}\dots b_n^{\xoverline{k_n}}}{c^{\xoverline{k_1+\cdots+k_n}}}\frac{x_1^{k_1}}{k_1!}\dots\frac{x_n^{k_n}}{k_n!},
\end{equation}
where $a^{\xoverline{k}}$ is the rising factorial
\begin{equation}
  a^{\xoverline{k}}\equiv\prod_{j=0}^{k-1}(a+j)=\frac{\Gamma(a+k)}{\Gamma(a)}.
\end{equation}
For $a$ being a non-positive integer the series only contains a finite number of terms, and it can be recast in the following form
\begin{equation}
\begin{split}
\label{eq:finite_sum_lauricella}
  &\binom{-c}{m}\ F_D^{(n)}(-m;\,b_1,\dots b_n;\,c;\,x_1,\dots x_n)\\
  &\quad=\sum_{k_1=0}^m\dots\sum_{k_n=0}^m \binom{-c-k_1-\dots-k_n}{m-k_1-\dots-k_n}\binom{b_1+k_1-1}{k_1}\dots \binom{b_n+k_n-1}{k_n}\ x_1^{k_1}\dots x_n^{k_n}\\
  &\quad=\sum_{\ell=0}^m\binom{-c-\ell}{m-\ell}\sum_{\substack{k_1,\,\dots\,k_{n}\geq0\\k_1+\cdots+k_{n}=\ell}}\,\prod_{i=1}^n\binom{b_i+k_i-1}{k_i}\,x_i^{k_i}.
\end{split}
\end{equation}
In general the function $F_D$ is not well-defined (or infinite) if $c$ is a non-positive integer. One can nevertheless make sense of the function in the case that both $a$ and $c$ are non-positive integers and $\left|a\right|\leq \left|c\right|$, as in this scenario the sum is finite and stops before the denominator $(c)_{k_1+\cdots+k_n}$ can diverge. In this scenario, we define the Lauricella function for $a=-m$ and $c=-m-j$, with $m$, $j$ being non-negative integers, to be the natural extension of Eq.~\eqref{eq:finite_sum_lauricella}:
\begin{equation}
\label{eq:def_lauricella_integer_c}
  \binom{m+j}{m}\ F_D^{(n)}(-m;\,b_1,\dots b_n;\,-m-j;\,x_1,\dots x_n)\equiv\sum_{\ell=0}^m\binom{m+j-\ell}{m-\ell}\sum_{\substack{k_1,\,\dots\,k_{n}\geq0\\k_1+\cdots+k_{n}=\ell}}\,\prod_{i=1}^n\binom{b_i+k_i-1}{k_i}\,x_i^{k_i}.
\end{equation}
Somewhat crucially for the rest of the discussion, with our definition of $F_D$ for $a=-m$ and $c=-m-j$, we have that
\begin{equation}
\begin{split}
\label{eq:continuity_of_lauricella}
  F_D^{(n)}(-m;\,b_1,\dots b_n;\,-m-j;\,x_1,\dots x_n)&=\lim_{\varepsilon\to0}\ F_D^{(n)}(-m;\,b_1,\dots b_n;\,-m-j+\varepsilon;\,x_1,\dots x_n)\\
  &\neq \lim_{\varepsilon\to0}\ F_D^{(n)}(-m+\varepsilon;\,b_1,\dots b_n;\,-m-j+\varepsilon;\,x_1,\dots x_n).
\end{split}
\end{equation}
In practice, with our definition, the function in the second line of Eq.~\eqref{eq:continuity_of_lauricella} is in general not continuous in the limit $\varepsilon\to0$, whereas the one in the first line of the equation is.

One of the most important properties of the Lauricella function is the Pfaff transformation, which can be formulated as follows in a condensed notation
\begin{equation}
  F_D^{(n)}(a;\,\textbf{b};\,c;\,\textbf{x})=F_D^{(n)}\hspace{-0.8mm}\left(c-a;\,\textbf{b};\,c;\,\frac{\textbf{x}}{\textbf{x}-1}\right)\prod(1-\textbf{x})^{-\textbf{b}}.
\end{equation}
In this notation, the boldface denotes a vector (the dimension of which is dictated by the number of arguments of the function), and expressions like $\textbf{x}/(\textbf{x}-1)$ or $(1-\textbf{x})^{-\textbf{b}}$ denote the vector obtained by the corresponding componentwise operation. Likewise, expressions like $\sum \textbf{x}$ or $\prod \textbf{x}$ denote the scalar obtained as the sum or product of the components of the vector. It is important to notice that the Pfaff transformation property holds only for values $c$ outside of the non-positive integers, so it does not hold for our extended version of the Lauricella function in Eq.~\eqref{eq:def_lauricella_integer_c}.

Now, turning back to the partition function, we notice that the similarity between  Eqs.~\eqref{eq:def_partition_function_1} and \eqref{eq:finite_sum_lauricella} is apparent, the latter only having an extra sum in front. This fact motivates the choice of a Lauricella function $F_D^{(L)}$, where the parameter $a=-m=-N$, and $b_j=g_j$. To get rid of the extra sum in Eq.~\eqref{eq:finite_sum_lauricella}, we can choose the parameter $c$ wisely. A choice of $c=-N+1$ sets the binomial coefficient $\binom{-c-\ell}{N-\ell}$ in the sum to zero if and only if $\ell<N$, which is what we want if we want to reproduce the result in Eq.~\eqref{eq:def_partition_function_1}. The downside is that we cannot simply define the Lauricella function with a parameter $c=-N+1$, since it is a non-positive integer with $\left|-N\right|>\left|-N+1\right|$, and makes the function ill-defined. To solve this problem we can define $c=-N+1+\varepsilon$ and consider the limit as $\varepsilon\to0$.

\theorem
\label{thm:partition_function_1}
{\em
From the definition above, the partition function can be expressed in the following form
\begin{equation}
\label{eq:partition_function_1}
\begin{split}
  \mathcal{Z}\left(N;\,\textbf{g}; \,\textbf{z}\right)&=\lim_{\varepsilon\to0}\, \binom{N-1-\varepsilon}{N}\, F_D^{(L)}(-N;\,\textbf{g};\,-N+1+\varepsilon;\,\textbf{z})\\
  &=\lim_{\varepsilon\to0}\, \binom{N-1-\varepsilon}{N}\ F_D^{(L)}\hspace{-0.8mm}\left(1+\varepsilon;\,\textbf{g};\,-N+1+\varepsilon;\,\frac{\textbf{z}}{\textbf{z}-1}\right)\prod(1-\textbf{z})^{-\textbf{g}}.
\end{split}
\end{equation}}

The proof of the theorem is immediate from the above discussion, the two forms of the partition function are related by a Pfaff transformation. We remark that the function in Eq.~\eqref{eq:partition_function_1} is not continuous in the limit $\varepsilon\to0$, so we cannnot simply replace the rhs of the equation with an analogous one where $\varepsilon$ is set to 0. 

Even though the result in Eq.~\eqref{eq:partition_function_1} is very compact, the $\varepsilon$ dependence can be quite subtle and troublesome. Thus, we introduce another form of the partition function, where the $\varepsilon$ drops from the binomial coefficient in front of the Lauricella function, or simply drops entirely from the expression. The following expression constitutes the main point of originality of the present work, and is well suited for practical computations, as we will be able to observe in the subsequent sections.

\theorem
\label{thm:partition_function_2}
{\em
From the definition above, the partition function can be expressed in the following form
\begin{equation}
\label{eq:partition_function_2}
\begin{split}
  \mathcal{Z}\left(N;\,\textbf{g}; \,\textbf{z}\right)&=\lim_{\varepsilon\to0}\ \sum_{i=1}^L\binom{N+g_i-1}{N}\, F_D^{(L-1)}\hspace{-0.8mm}\left(-N+\varepsilon;\,\textbf{g}_{(i)};\,-N-g_i+1+\varepsilon;\,\textbf{z}_{(i)}\right) z_i^N\\
  &=\sum_{i=1}^L \binom{N+g_i-1}{N}\, F_D^{(L-1)}\hspace{-0.8mm}\left(-g_i+1;\,\textbf{g}_{(i)};\,-N-g_i+1;\,\frac{\textbf{z}_{(i)}}{\textbf{z}_{(i)}-1}\right)\left[\prod(1-\textbf{z}_{(i)})^{-\textbf{g}_{(i)}}\right] z_i^N,
\end{split}
\end{equation}
where $\textbf{g}_{(i)}\equiv\left(g_1,\,\dots\,\widehat{g_i},\,\dots\, g_{L}\right),$ and $\textbf{z}_{(i)}\equiv\left(z_1/z_i,\,\dots\,\widehat{z_i/z_i},\,\dots\,z_L/z_i\right)$. 
} 

Before proving Thm.~\ref{thm:partition_function_2}, we shall make some remarks about it. The function in the first line of Eq.~\eqref{eq:partition_function_2} is again not continuous in the limit $\varepsilon\to0$, but in this case the Pfaff transformation allows us to get rid of this limit:
\begin{equation}
\begin{split}
\label{eq:pfaff_transformation}
  &\lim_{\varepsilon\to0}\ F_D^{(L-1)}\hspace{-0.8mm}\left(-N+\varepsilon;\,\textbf{g}_{(i)};\,-N-g_i+1+\varepsilon;\,\textbf{z}_{(i)}\right)\\
  &\quad=\lim_{\varepsilon\to0}\ F_D^{(L-1)}\hspace{-0.8mm}\left(-g_i+1;\,\textbf{g}_{(i)};\,-N-g_i+1+\varepsilon;\,\frac{\textbf{z}_{(i)}}{\textbf{z}_{(i)}-1}\right)\prod(1-\textbf{z}_{(i)})^{-\textbf{g}_{(i)}}\\
  &\quad=F_D^{(L-1)}\hspace{-0.8mm}\left(-g_i+1;\,\textbf{g}_{(i)};\,-N-g_i+1;\,\frac{\textbf{z}_{(i)}}{\textbf{z}_{(i)}-1}\right)\prod(1-\textbf{z}_{(i)})^{-\textbf{g}_{(i)}}.
\end{split}
\end{equation}
In the last line, even though the parameter $c$ approaches the non-positive integer $-N-g_i+1$, we were able to safely take the limit $\varepsilon\to0$ inside the argument of the function because the parameter $a$ is constant in $\varepsilon$ and equal to the non-positive integer $-g_i+1$, and moreover $\left|-g_i+1\right|\leq\left|-N-g_i+1\right|$, which are the requirements of Eq.~\eqref{eq:continuity_of_lauricella}. 

Together with the binomial prefactor, we can then explicitly write the summand in Eq.~\eqref{eq:partition_function_2} as
\begin{equation}
\begin{split}
\label{eq:summands_partition_func}
  &\lim_{\varepsilon\to0}\ \binom{N+g_i-1}{N}\, F_D^{(L-1)}\hspace{-0.8mm}\left(-N+\varepsilon;\,\textbf{g}_{(i)};\,-N-g_i+1+\varepsilon;\,\textbf{z}_{(i)}\right) z_i^N\\
  & \quad=\binom{N+g_i-1}{N}\, F_D^{(L-1)}\hspace{-0.8mm}\left(-g_i+1;\,\textbf{g}_{(i)};\,-N-g_i+1;\,\frac{\textbf{z}_{(i)}}{\textbf{z}_{(i)}-1}\right)\left[\prod(1-\textbf{z}_{(i)})^{-\textbf{g}_{(i)}}\right] z_i^N\\
  &\quad=\left\{\sum_{\ell=0}^{g_i-1}\binom{N+g_i-1-\ell}{N}\sum_{\substack{k_1,\,\dots\,\widehat{k_i},\,\dots\,k_L\geq0\\k_1+\,\cdots\,+\widehat{k_i}+\,\cdots\,+k_L=\ell}}\prod_{\substack{m=1\\m\neq i}}^L\left[\binom{g_m-1+k_m}{g_m-1}\left(1-e^{-\beta(E_i-E_m)}\right)^{-k_m}\right]\right\}\\
  &\hspace{1.5cm} \times\left[\prod_{\substack{j=1\\j\neq i}}^L\left(1-e^{\beta(E_i-E_j)}\right)^{-g_j}\right]e^{-\beta NE_i},
\end{split}
\end{equation}
where we made use of Eq.~\eqref{eq:def_lauricella_integer_c}. In summary, at the cost of inserting a summation over every energy level, we were able to obtain an expression without the $\varepsilon$ limit.

Thm.~\ref{thm:partition_function_2} has an immediate corollary, which expresses a remarkably simple formula for the partition function in the case of all degeneracies being equal to 1.

\corollary
{\em
In the case of all degeneracies being equal to 1, the partition function simplifies to
\begin{equation}
\label{eq:partition_function_degeneracies_1}
  \mathcal{Z}\left(N;\,\textbf{1}; \,\textbf{z}\right)=\sum_{i=1}^L\dfrac{z_i^N}{\prod\limits_{\substack{j=1\\j\neq i}}^L\left(1-z_j/z_i\right)}=\sum_{i=1}^L\dfrac{e^{-\beta NE_i}}{\prod\limits_{\substack{j=1\\j\neq i}}^L\left(1-e^{\beta(E_i-E_j)}\right)}.
\end{equation}}

This corollary readily follows from Eq.~\eqref{eq:partition_function_2} and the identity
\begin{equation}
  F_D^{(n)}(a;\,\textbf{b};\,a;\,\textbf{x})=\prod(1-\textbf{x})^{-\textbf{b}},
\end{equation}
that holds for any value of $a$ outiside of the non-positive integers. Alternatively, looking at the Pfaff transformation again in Eq.~\eqref{eq:partition_function_2}, it follows from the identity
\begin{equation}
  F_D^{(n)}(0;\,\textbf{b};\,a;\,\textbf{x})=1,
\end{equation}
that holds for every $a$. We now give the proof of Thm.~\ref{thm:partition_function_2}.

\begin{proof}\textit{of Thm.~\ref{thm:partition_function_2}.} To prove the theorem, we will argue by a double induction. First, we will prove it for one energy level without degeneracy, i.e.~$L=1$ and $g_1=1$. Then we will suppose that it holds for $L=\ell$ energy levels, $\ell\geq1$, with $g_1=\dots=g_\ell=1$, and we will prove that it hols for $L=\ell+1$ levels with $g_1=\dots=g_\ell=g_{\ell+1}=1$. Then, we will suppose that it holds for arbitrary values of $L$ and arbitrary values of the degeneracies, such that $g_1+\dots+g_L=L+k$, for some fixed $k\geq0$, and then we will argue that it holds also for arbitrary degeneracies such that $g_1+\dots+g_L=L+k+1$. Note that the first inductive step represent the base case for the second inductive step, with $k=0$.

It is immediate to conclude from Eq.~\eqref{eq:def_partition_function_1} the base case when $L=1$ and $g_1=1$:
\begin{equation}
  \mathcal{Z}\hspace{-0.8mm}\left(N;\,1; \,z_1\right)=z_1^N.
\end{equation}
This is equal to the form in Eq.~\eqref{eq:partition_function_2}, provided that we identify $F_D^{(0)}\equiv1$.

Now suppose by induction that Eq.~\eqref{eq:partition_function_2} holds for some $L=\ell$, with $\ell\geq1$, when all the degeneracies are $g_1=  \dots=g_\ell=1$, and let us prove that it also holds for $L=\ell+1$ levels with degeneracies $g_1=  \dots=g_\ell=g_{\ell+1}=1$.  This implies that Eq.~\eqref{eq:partition_function_2} for $\ell$ energy levels reduces to Eq.~\eqref{eq:partition_function_degeneracies_1} by induction hypothesis. To prove the induction step, we need to establish Eq.~\eqref{eq:partition_function_degeneracies_1} for $\ell+1$ energy levels. We start by recasting the sum in Eq.~\eqref{eq:def_partition_function_2} as 
\begin{equation}
    \mathcal{Z}(N;\,\textbf{g};\,\textbf{z})=\sum_{\substack{n_1,\,\dots\,n_{L'}\geq0\\n_1+\cdots+n_{L'}=N}}\ \prod_{i=1}^{L'} z_i'{}^{n_i}=\sum_{n_1=0}^N\ \sum_{n_2=0}^{N-n_1}\dots\sum_{n_{L'-1}=0}^{N-n_1-\cdots-n_{L'-2}} z'_{L'}{}^{N-n_1-\cdots-n_{L'-1}}\ \prod_{i=1}^{L'-1}z_i'{}^{n_i}.
\end{equation}
If we now change variables to
\begin{equation}
  \begin{dcases}
    k_1=n_1\\
    k_2=n_1+n_2\\
    \hspace{0.95cm}\vdots\\
    k_{L'-2}=n_1+\cdots+n_{L'-3}+n_{L'-2}\\
    k_{L'-1}=n_1+\cdots+n_{L'-3}+n_{L'-2} +n_{L'-1},  
  \end{dcases}
\end{equation}
the partition function takes the form
\begin{equation}
\begin{split}
  \mathcal{Z}(N;\,\textbf{g};\,\textbf{z})&=\sum_{k_1=0}^{N}\ \sum_{k_2=k_1}^{N}\dots\sum_{k_{L'-1}=k_{L'-2}}^{N} z'_{L'}{}^{N-k_{L'-1}}\left(\prod_{i=2}^{L'-1}z'_{i}{}^{k_{i}-k_{i-1}}\right)z'_1{}^{k_1}\\
  &=\sum_{k_1=0}^{N}\ \sum_{k_2=k_1}^{N}\dots\sum_{k_{L'-1}=k_{L'-2}}^{N} z'_{L'}{}^{N}\ \prod_{i=1}^{L'-1}(z'_{i}/z'_{i+1})^{k_i}.
\end{split}
\end{equation}
In our case where all the degeneracies are 1 we have that $L'=L$ and $z'_j=z_j$. Now, for $\ell+1$ levels, we have
\begin{equation}
\begin{split}
  &\mathcal{Z}\left(N;\,1,\dots 1,1; \,z_1,\dots z_{\ell},z_{\ell+1}\right)\\
  &\quad=\sum_{k_1=0}^{N}\dots\sum_{k_{\ell-1}=k_{\ell-2}}^{N}\ \sum_{k_{\ell}=k_{\ell-1}}^{N}z_{\ell+1}^N\ \prod_{i=1}^{\ell}(z_i/z_{i+1})^{k_i}\\
  &\quad=\sum_{k_1=0}^{N}\dots\sum_{k_{\ell-1}=k_{\ell-2}}^{N}z_{\ell+1}^N\ \frac{(z_{\ell}/z_{\ell+1})^{k_{\ell-1}}-(z_{\ell}/z_{\ell+1})^{N+1}}{1-z_{\ell}/z_{\ell+1}}\ \prod_{i=1}^{\ell-1}(z_i/z_{i+1})^{k_i}\\
  &\quad=\frac{\mathcal{Z}\left(N;\,1,\dots 1,1; \,z_1,\dots z_{\ell-1},z_{\ell+1}\right)}{1-z_{\ell}/z_{\ell+1}}+\frac{\mathcal{Z}\left(N;\,1,\dots 1,1; \,z_1,\dots z_{\ell-1},z_{\ell}\right)}{1-z_{\ell+1}/z_{\ell}}\\
  &\quad=\frac{1}{1-z_{\ell}/z_{\ell+1}}\sum_{\substack{i=1\\i\neq \ell}}^{\ell+1}\dfrac{z_i^N}{\prod\limits_{\substack{j=1\\j\neq i,\ell}}^{\ell+1}\left(1-z_j/z_i\right)}+\frac{1}{1-z_{\ell+1}/z_{\ell}}\sum_{i=1}^\ell\dfrac{z_i^N}{\prod\limits_{\substack{j=1\\j\neq i}}^\ell\left(1-z_j/z_i\right)}\\
  &\quad=\sum_{i=1}^{\ell-1}\left[\frac{1}{\left(1-z_{\ell}/z_{\ell+1}\right)\left(1-z_{\ell+1}/z_{i}\right)}+\frac{1}{\left(1-z_{\ell+1}/z_{\ell}\right)\left(1-z_{\ell}/z_{i}\right)}\right]\dfrac{z_i^N}{\prod\limits_{\substack{j=1\\j\neq i}}^{\ell-1}\left(1-z_j/z_i\right)}+\sum_{i=\ell}^{\ell+1}\dfrac{z_i^N}{\prod\limits_{\substack{j=1\\j\neq i}}^{\ell+1}\left(1-z_j/z_i\right)}\\
  &\quad=\sum_{i=1}^{\ell-1}\frac{1}{\left(1-z_\ell/z_i\right)\left(1-z_{\ell+1}/z_i\right)}\dfrac{z_i^N}{\prod\limits_{\substack{j=1\\j\neq i}}^{\ell-1}\left(1-z_j/z_i\right)}+\sum_{i=\ell}^{\ell+1}\dfrac{z_i^N}{\prod\limits_{\substack{j=1\\j\neq i}}^{\ell+1}\left(1-z_j/z_i\right)}\\
  &\quad =\sum_{i=1}^{\ell+1}\dfrac{z_i^N}{\prod\limits_{\substack{j=1\\j\neq i}}^{\ell+1}\left(1-z_j/z_i\right)}.
\end{split}
\end{equation}
This induction establishes that Eq.~\eqref{eq:partition_function_2} holds for arbitrary values of $L$, with degeneracies $g_1=\dots=g_L=1$.

In order to prove our claim for arbitrary degeneracies, we assume by induction that for some $k\geq0$ Eq.~\eqref{eq:partition_function_2} holds for arbitrary $L$ and arbitrary degeneracies such that $g_1+\dots+g_L=L+k$, and now we prove that this statement holds also for $k+1$. Now, if $g_1+\dots+g_L=L+k+1$ with $k\geq0$, there exists one degeneracy, say wlog $g_1$, such that $g_1>1$. From Eq.~\eqref{eq:def_partition_function_2} it is immediate to check that
\begin{equation}
\label{eq:limit_for_z_implicit}
  \mathcal{Z}\left(N;\,g_1+1,g_2,\dots g_L; \,z_1,z_2,\dots z_L\right)=\lim_{z_0\to z_1}\mathcal{Z}\left(N;\,1,g_1,g_2,\dots g_L; \,z_0,z_1,z_2,\dots z_L\right).
\end{equation}
By adding one energy level we obtained in the rhs of Eq.~\eqref{eq:limit_for_z_implicit} a partition function that satisfy the induction step assumption, so now we can substitute Eq.~\eqref{eq:partition_function_2} and evaluate the limit $z_0\to z_1$. It is convenient to define $x\equiv z_1/z_0$, rewrite $z_0$ in terms of $x$, and consider the equivalent limit $x\to1$. Now we have that
\begin{equation}
\begin{split}
\label{eq:limit_for_z}
   &\mathcal{Z}\left(N;\,g_1+1,g_2,\dots g_L; \,z_1,z_2,\dots z_L\right)\\
   &\quad=\lim_{x\to1}\lim_{\varepsilon\to0}\left\{\vphantom{\sum_1^2}F_D^{(L)}\hspace{-0.8mm}\left(-N+\varepsilon;\,g_1,\,\textbf{g}_{(1)};\,-N+\varepsilon;\,x,\,x\,\textbf{z}_{(1)}\right) x^{-N}z_1^N \right.\\
   &\hspace{2.5cm}+\binom{N+g_1-1}{N}\,F_D^{(L)}\hspace{-0.8mm}\left(-N+\varepsilon;\,1,\,\textbf{g}_{(1)};\,-N-g_1+1+\varepsilon;\,x^{-1},\,\textbf{z}_{(1)}\right) z_1^N\\
   &\hspace{2.5cm}\left.+\sum_{i=2}^{L}\binom{N+g_i-1}{N}\,F_D^{(L)}\hspace{-0.8mm}\left(-N+\varepsilon;\,1,\,\textbf{g}_{(i)};\,-N-g_i+1+\varepsilon;\,x^{-1}z_1/z_i,\,\textbf{z}_{(i)}\right) z_i^N\right\}.
\end{split}
\end{equation}

We first evaluate the last summand, which one can easily check not to be singular in the limit $x\to1$. This can be done by converting the summand using the Pfaff transformation (which removes the limit $\varepsilon\to0$), and the end result is that
\begin{equation}
\begin{split}
\label{eq:other_lauricella}
  &\lim_{x\to1}\lim_{\varepsilon\to0} \,F_D^{(L)}\hspace{-0.8mm}\left(-N+\varepsilon;\,1,\,\textbf{g}_{(i)};\,-N-g_i+1+\varepsilon;\,x^{-1}z_1/z_i,\,\textbf{z}_{(i)}\right)\\
  &\quad=\lim_{\varepsilon\to0}\, F_D^{(L)}\hspace{-0.8mm}\left(-N+\varepsilon;\,1,\,g_1,\,\dots\,\hat{g}_i,\,\dots\, g_{L};\,-N-g_i+1+\varepsilon;\,z_1/z_i,\,z_1/z_i,\,\dots\,\widehat{z_i/z_i},\,\dots\,z_L/z_i\right)\\
  &\quad=\lim_{\varepsilon\to0}\, F_D^{(L-1)}\hspace{-0.8mm}\left(-N+\varepsilon;\,g_1+1,g_2,\,\dots\,\hat{g}_i,\,\dots\, g_{L};\,-N-g_i+1+\varepsilon;\,z_1/z_i,\,z_2/z_i,\,\dots\,\widehat{z_i/z_i},\,\dots\,z_L/z_i\right),
\end{split}
\end{equation}
which reproduces the correct result that we want. The last equality is given via the following property of the Lauricella function
\begin{equation}
  F_D^{(n)}(a;\,\textbf{b},b',b'';\,c;\,\textbf{x},y,y)=F_D^{(n-1)}(a;\,\textbf{b},b'+b'';\,c;\,\textbf{x},y).
\end{equation}

We now focus on the first summand in Eq.~\eqref{eq:limit_for_z}, which is instead singular as $x\to1$
\begin{equation}
\label{eq:first_summand}
  \lim_{\varepsilon\to0}\, F_D^{(L)}\hspace{-0.8mm}\left(-N+\varepsilon;\,g_1,\,\textbf{g}_{(1)};\,-N+\varepsilon;\,x,\,x\,\textbf{z}_{(1)}\right)x^{-N}=(1-x)^{-g_1}\,x^{-N}\,\prod(1-x\, \textbf{z}_{(1)})^{-\textbf{g}_{(1)}}.
\end{equation}
This term has a pole of order $g_1$ at $x=1$, but since the limit in Eq.~\eqref{eq:limit_for_z_implicit} is clearly finite, the divergence in Eq.~\eqref{eq:first_summand} must be compensated by the divergence of the second summand of Eq.~\eqref{eq:limit_for_z}. All of this means that for the limit in Eq.~\eqref{eq:limit_for_z}, we are only interested in the $0^{\text{th}}$ order term in the Laurent expansion of Eq.~\eqref{eq:first_summand} at $x=1$. This can be evaluated from the following Taylor series at $x=1$
\begin{equation}
  x^{-n}=\sum_{j=0}^\infty\,\binom{n+j-1}{j}(1-x)^j,
\end{equation}
\begin{equation}
  (1-xy)^{-g}=(1-y)^{-g}\,\sum_{j=0}^\infty\,\binom{g+j-1}{j}\left(\frac{y}{y-1}\right)^j(1-x)^j,
\end{equation}
which readily imply that 
\begin{equation}
\begin{split}
  &(1-x)^{-g_1}\,x^{-N}\,\prod(1-x\, \textbf{z}_{(1)})^{-\textbf{g}_{(1)}}\\
  &\quad=\left\{\sum_{j=0}^\infty\sum_{\textbf{m}\geq0} \binom{N+j-1}{j}\prod\left[\binom{\textbf{g}_{(1)}+\textbf{m}-1}{\textbf{m}}\left(\frac{\textbf{z}_{(1)}}{\textbf{z}_{(1)}-1}\right)^{\textbf{m}}\right](1-x)^{-g_1+j+\sum\textbf{m}}\right\}\prod(1-\textbf{z}_{(1)})^{-\textbf{g}_{(1)}}.
\end{split}
\end{equation}
We can extract its $0^{\text{th}}$ order term in the $(1-x)$ expansion, which happens whenever $j+\sum\textbf{m}=g_1$, and it is
\begin{equation}
\label{eq:order_zero_1}
  \left\{\sum_{\ell=0}^{g_1}\sum_{\substack{\textbf{m}\geq0\\\sum\textbf{m}=\ell}}\binom{N+g_1-1-\ell}{N-1}\prod\left[\binom{\textbf{g}_{(1)}+\textbf{m}-1}{\textbf{m}}\left(\frac{\textbf{z}_{(1)}}{\textbf{z}_{(1)}-1}\right)^{\textbf{m}}\right]\right\}\prod(1-\textbf{z}_{(1)})^{-\textbf{g}_{(1)}}.
\end{equation}
On the other hand, the second summand in Eq.~\eqref{eq:limit_for_z} can be written as 
\begin{equation}
\begin{split}
  &\lim_{\varepsilon\to0}\binom{N+g_1-1}{N}\,F_D^{(L)}\hspace{-0.8mm}\left(-N+\varepsilon;\,1,\,\textbf{g}_{(1)};\,-N-g_1+1+\varepsilon;\,x^{-1},\,\textbf{z}_{(1)}\right)\\
  &\quad=\left\{\sum_{\ell=0}^{g_1-1}\binom{N+g_1-1-\ell}{N}\sum_{\substack{m_0,\,\textbf{m}\geq0\\m_0+\sum\textbf{m}=\ell}}(1-x)^{-m_0}\prod\left[\binom{\textbf{g}_{(1)}+\textbf{m}-1}{\textbf{m}}\left(\frac{\textbf{z}_{(1)}}{\textbf{z}_{(1)}-1}\right)^{\textbf{m}}\right]\right\}\\
  &\hspace{1.5cm} \times\left(1-x^{-1}\right)^{-1}\prod\left(1-\textbf{z}_{(1)}\right)^{-\textbf{g}_{(1)}},
\end{split}
\end{equation}
and its $0^{\text{th}}$ order term in the $(1-x)$ expansion happens whenever $m_0=0$, and it is
\begin{equation}
\label{eq:order_zero_2}
  \left\{\sum_{\ell=0}^{g_1-1}\sum_{\substack{\textbf{m}\geq0\\\sum\textbf{m}=\ell}}\binom{N+g_1-1-\ell}{N}\prod\left[\binom{\textbf{g}_{(1)}+\textbf{m}-1}{\textbf{m}}\left(\frac{\textbf{z}_{(1)}}{\textbf{z}_{(1)}-1}\right)^{\textbf{m}}\right]\right\}\prod(1-\textbf{z}_{(1)})^{-\textbf{g}_{(1)}}.
\end{equation}
Now, by means of the Pascal's triangle identity
\begin{equation}
  \binom{N+g_1-1-\ell}{N-1}+\binom{N+g_1-1-\ell}{N}=\binom{N+g_1-\ell}{N},
\end{equation}
we can combine Eqs.~\eqref{eq:order_zero_1} and \eqref{eq:order_zero_2} to obtain the correct limit as $x\to1$ of the first two summands in Eq.~\eqref{eq:limit_for_z}, which is
\begin{equation}
\begin{split}
  &\lim_{x\to1} \lim_{\varepsilon\to0} \left\{\vphantom{\binom{1}{1}}F_D^{(L)}\hspace{-0.8mm}\left(-N+\varepsilon;\,g_1,\,\textbf{g}_{(1)};\,-N+\varepsilon;\,x,\,x\,\textbf{z}_{(1)}\right)x^{-N}\right.\\
   &\hspace{2cm}\left.+\binom{N+g_1-1}{N}\,F_D^{(L)}\hspace{-0.8mm}\left(-N+\varepsilon;\,1,\,\textbf{g}_{(1)};\,-N-g_1+1+\varepsilon;\,x^{-1},\,\textbf{z}_{(1)}\right)\right\}\\
   &\quad=\left\{\sum_{\ell=0}^{g_1}\sum_{\substack{\textbf{m}\geq0\\\sum\textbf{m}=\ell}}\binom{N+g_1-\ell}{N}\prod\left[\binom{\textbf{g}_{(1)}+\textbf{m}-1}{\textbf{m}}\left(\frac{\textbf{z}_{(1)}}{\textbf{z}_{(1)}-1}\right)^{\textbf{m}}\right]\right\}\prod(1-\textbf{z}_{(1)})^{-\textbf{g}_{(1)}} \\
   &\quad = \lim_{\varepsilon\to0} \binom{N+g_1}{N}\,F_D^{(L-1)}\hspace{-0.8mm}\left(-N+\varepsilon;\,\textbf{g}_{(1)};\,-N-g_1+\varepsilon;\,\textbf{z}_{(1)}\right).
\end{split}
\end{equation}
This result, combined with Eq.~\eqref{eq:other_lauricella}, finishes the proof by induction of the desired claim.
\end{proof}

\section{Some alternative representations of the partition function}

\label{sec:alternative_reps}

\subsection{The Carlson R-function representation and iterative formulas}

One can introduce the Carlson $R$-function (see \cite{CARLSON1963452}) via the Lauricella $F_D$ function
\begin{equation}
  R^{(n)}_{\alpha}(\textbf{b};\,\textbf{x})\equiv F_D^{(n)}(-\alpha;\,\textbf{b};\,{\textstyle\sum}\textbf{b};\,\textbf{1}-\textbf{x}).
\end{equation}
This function is now homogeneous
\begin{equation}
  R^{(n)}_{\alpha}(\textbf{b};\,t\textbf{x})=t^\alpha R^{(n)}_{\alpha}(\textbf{b};\,\textbf{x}),
\end{equation}
so we can use it to go backwards and rewrite the Lauricella $F_D$ functions in terms of it
\begin{equation}
  F_D^{(n)}(a;\,\textbf{b};\,c;\,\textbf{x})=R_{-a}^{(n+1)}(\textbf{b},c-{\textstyle\sum}\textbf{b};\,\textbf{1}-\textbf{x},1).
\end{equation}
The Pfaff transformation of the Lauricella function translates to
\begin{equation}
  R^{(n)}_{\alpha}(\textbf{b};\,\textbf{z})=R^{(n)}_{-\alpha-\sum\textbf{b}}(\textbf{b};\,1/\textbf{z})\,\prod\textbf{z}^{-\textbf{b}}.
\end{equation}
Moreover, this function has a nice integral representation as a Dirichlet average
\begin{equation}
  R^{(n)}_{\alpha}(\textbf{b};\,\textbf{z})=\int_{[0,1]^n} d\mu_{\textbf{b}}(\textbf{u})\,(\textbf{u}\cdot\textbf{z})^{\alpha},
\end{equation}
where the measure of integration is
\begin{equation}
  d\mu_{\textbf{b}}(\textbf{u})=\left(\prod d\textbf{u}\, \textbf{u}^{\textbf{b}-1}\right)\, \frac{\delta\left(\sum\textbf{u}-1\right)}{B(\textbf{b})},\quad 
  B(\textbf{b})= \frac{\prod \Gamma(\textbf{b})}{\Gamma(\sum\textbf{b})},
\end{equation}
and in general this function satisfies some nicer properties than the ordinary Lauricella function (see \cite{CARLSON1963452} for a more complete discussion). 

For our purposes, it means that we can rewrite the partition function in Eq.~\eqref{eq:partition_function_1} as 
\begin{equation}
\label{eq:carlson_partition_1}
\begin{split}
  \mathcal{Z}(N;\,\textbf{g};\,\textbf{z})&=\lim_{\varepsilon\to0}\binom{N-1-\varepsilon}{N}\,R^{(L+1)}_{N}(\tilde{\textbf{g}}_{\varepsilon};\,\tilde{\textbf{z}})\\
  &=\lim_{\varepsilon\to0}\binom{N-1-\varepsilon}{N}\,R^{(L+1)}_{-1-\varepsilon}\hspace{-0.8mm}\left(\tilde{\textbf{g}}_{\varepsilon};\,1/\tilde{\textbf{z}} \right)\,\prod \tilde{\textbf{z}}^{-\tilde{\textbf{g}}_{\varepsilon}},
\end{split}
\end{equation}
where $\tilde{\textbf{g}}_{\varepsilon}=(\textbf{g},-N-\sum\textbf{g}+1+\varepsilon)$ and $\tilde{\textbf{z}}=(1-\textbf{z},1)$. Alternatively we can recast Eq.~\eqref{eq:partition_function_2} as
\begin{equation}
\label{eq:carlson_partition_2}
\begin{split}
  \mathcal{Z}(N;\,\textbf{g};\,\textbf{z})&=\lim_{\varepsilon\to0}\,\sum_{i=1}^L\binom{N+g_i-1}{N}\, R^{(L)}_{N-\varepsilon}\hspace{-0.8mm}\left(\tilde{\textbf{g}}_{(i),\varepsilon};\,\tilde{\textbf{z}}_{(i)}\right)\\
  &=\sum_{i=1}^L\binom{N+g_i-1}{N}\,R^{(L)}_{g_i-1}\hspace{-0.8mm}\left(\tilde{\textbf{g}}_{(i),0};\,1/\tilde{\textbf{z}}_{(i)} \right)\,\prod \tilde{\textbf{z}}_{(i)}^{-\tilde{\textbf{g}}_{(i),0}},
\end{split}
\end{equation}
where $\tilde{\textbf{g}}_{(i),\varepsilon}\equiv\left(\textbf{g}_{(i)},\,-N-\sum \textbf{g}+1+\varepsilon\right)$ and $\tilde{\textbf{z}}_{(i)}\equiv\left(z_i-z_1,\dots\widehat{z_i-z_i}\dots,z_i-z_L,\,z_i\right)$. For Eq.~\eqref{eq:carlson_partition_2} we made use of the homogeneity to absorb the $z_i^N$ factor.

Moreover, whenever $m$ is a non-negative integer, we can recast the Carlson function as
\begin{equation}
\label{eq:iterative_D}
  R^{(n)}_m(\textbf{b};\,\textbf{z})=\frac{\Gamma(m+1)\,\Gamma(\sum\textbf{b})}{\Gamma(m+\sum\textbf{b})}\,D_m^{(n)}(\textbf{b};\,\textbf{z}),
\end{equation}
where $D_m^{(n)}$ is iteratively defined (see \cite{Glusenkamp2018}) by
\begin{equation}
  D^{(n)}_0(\textbf{b};\,\textbf{z})\equiv1,\quad D^{(n)}_m(\textbf{b};\,\textbf{z})\equiv\frac{1}{m}\sum_{j=1}^m (\textbf{b}\cdot \textbf{z}^j)\,D^{(n)}_{m-j}(\textbf{b};\,\textbf{z}).
\end{equation}
We can apply this formula to the first line of Eq.~\eqref{eq:carlson_partition_1} and the second line of Eq.~\eqref{eq:carlson_partition_2}, since in these cases the Carlson function $R_{\alpha}$ has a non-negative integer value of $\alpha$. The factor $\Gamma(m+1) \,\Gamma(\sum\textbf{b})/\Gamma(m+\sum\textbf{b})$, which for $m\neq0$ can be rewritten as $m\,B(m,\sum\textbf{b})$, can be seen to cancel the binomial coefficient present in Eqs.~\eqref{eq:carlson_partition_1} and \eqref{eq:carlson_partition_2}, leaving only a factor of $(-1)^N$ and $(-1)^{g_i-1}$ respectively, which can then be reabsorbed inside the Carlson function by homogeneity.

From this discussion it is then immediate to justify the following proposition, which establishes the main way in which the partition functions can be calculated.

\prop
\label{prop:iterative_formulas}
{\em
The Carlson $R$-function  representation gives us the following iterative formulas to calculate the partition functions
\begin{equation}
\label{eq:iterative_part_func}
  \mathcal{Z}(N;\,\textbf{g};\,\textbf{z})=D_{N}^{(L+1)}(\tilde{\textbf{g}}_0;\,-\tilde{\textbf{z}}),
\end{equation}
and 
\begin{equation}
\label{eq:iterative_part_func_dual}
  \mathcal{Z}(N;\,\textbf{g};\,\textbf{z})=\sum_{i=1}^L\,D_{g_i-1}^{(L)}\hspace{-0.8mm}\left(\tilde{\textbf{g}}_{(i),0};\,-1/\tilde{\textbf{z}}_{(i)}\right)\,\prod \tilde{\textbf{z}}_{(i)}^{-\tilde{\textbf{g}}_{(i),0}}.
\end{equation} 
}

These formulas represent our best computational way to efficiently calculate the canonical partition functions, because $D_m^{(n)}$ can be calculated with $\mathcal{O}(nm+m^2)$ operations, and the interplay between the two shows that one can iterate over $m$ being equal to either $N$ or $g_i-1$, depending on whichever is most convenient.

These formulas complement the usual recursion relation 
\begin{equation}
\label{eq:iterative_part_func_2}
  \mathcal{Z}(N;\,\textbf{g};\,\textbf{z})=D_{N}^{(L)}(\textbf{g};\,\textbf{z}),
\end{equation}
which is very well-known in the literature (see \cite{Borrmann1993RecursionFF}). With respect to Eq.~\eqref{eq:iterative_part_func_2}, the formula in Eq.~\eqref{eq:iterative_part_func} does not really constitute a computational improvement, whereas Eq.~\eqref{eq:iterative_part_func_dual} is very well-suited for computations where the number of particles $N$ is large, but the number of levels, weighted with their degeneracy, is small in comparison.

\subsection{Generalized Vandermonde matrices and the Weyl character formula}

Another interesting representation of the partition function exists, as a determinant of a particular generalization of a Vandermonde matrix. If we recall from Eq.~\eqref{eq:definition_of_energies} that $L'=\sum\textbf{g}$, we can define the $L'$-dimensional column vector $f_{\alpha}(t)$ as
\begin{equation}
  f_\alpha(t)\equiv
  \begin{pmatrix}
    1 & t & t^2 & \cdots & t^{L'-2} & t^{\alpha+L'-1}
  \end{pmatrix}^{T},
\end{equation}
and construct with it the $L'\times g_i$ matrix $B_{i,\alpha}$ as such
\begin{equation}
\label{eq:block_matrix}
  B_{i,\alpha}\equiv
  \begin{pmatrix}
    f_\alpha(z_i)&
    f'_\alpha(z_i)&
    \dfrac{1}{2}f''_\alpha(z_i)&
    \cdots&
    \dfrac{1}{(g_i-1)!}f^{(g_i-1)}_\alpha(z_i)
  \end{pmatrix}.
\end{equation}
Alternatively the entries of $B_{i,\alpha}$ are characterized by
\begin{equation}
  (B_{i,\alpha})_{m,n}=\binom{m+\alpha\,\delta_{m,L'}-1}{n-1}\,z_i^{m+\alpha \,\delta_{m,L'}-n},\quad \forall m\in\{1,\dots L'\},\ \forall n\in\{1,\dots g_i\}.
\end{equation}
We can use the $B_{i,\alpha}$ blocks to construct a $L'\times L'$ matrix $M_\alpha$ as such
\begin{equation}
  M_{\alpha}\equiv
  \begin{pmatrix}
    B_{1,\alpha} & B_{2,\alpha} & \cdots & B_{L,\alpha}
  \end{pmatrix}.
\end{equation}
If $\alpha=0$, the matrix $M_0$ is known as a confluent Vandermonde matrix, which is itself a generalization of an ordinary Vandermonde matrix (the latter is recovered if we additionally set $\textbf{g}=\textbf{1}$). For the confluent Vandermonde matrix, we have the following elegant form of the determinant (see \cite{Kalman_Vandermonde})
\begin{equation}
  \det(M_0)=\prod_{1\leq i<j\leq L}(z_j-z_i)^{g_i\,g_j},
\end{equation}
which is a generalization of the well-known formula for the determinant of an ordinary Vandermonde matrix.


\prop
\label{prop:matrix_det}
{\em
Given the previous definition of $M_\alpha$, we can recast the partition function as the matrix determinant
\begin{equation}
\label{eq:determinant_part_func}
  \mathcal{Z}(N;\,\textbf{g};\,\textbf{z})=\det\hspace{-0.8mm}\left(M_N\,M_0^{-1}\right)=\frac{\det(M_N)}{\det(M_0)}=\frac{\det(M_N)}{\prod\limits_{1\leq i<j\leq L}(z_j-z_i)^{g_i\,g_j}}.
\end{equation}
}

\begin{proof}\textit{of Prop.~\ref{prop:matrix_det}.}
This formula can be immediately justified in the case of $\textbf{g}=\textbf{1}$ from the form of the partition function in Eq.~\eqref{eq:partition_function_degeneracies_1} after writing the sum with a common denominator. The case for a general value of $\textbf{g}$ can be established by carefully taking the coincidence limits of energy levels in Eq.~\eqref{eq:determinant_part_func} with $L'$ distinct energy levels of degeneracy 1. The way to take such coincidence limits is basically the same as when dealing with confluent Vandermonde matrices in \cite{Kalman_Vandermonde}, and one quickly obtains the blocks $B_{i,\alpha}$ as in Eq.~\eqref{eq:block_matrix}.
\end{proof}

From another perspective, we can establish Eq.~\eqref{eq:determinant_part_func} by noticing that the partition function is simply the Schur polynomial associated to the partition $(0,\dots 0,N)$, also known as the complete homogeneous symmetric polynomial of degree $N$. We recall that if we have a partition $\boldsymbol{\lambda}\equiv(\lambda_1,\dots\lambda_n)$, with $\lambda_1\leq\dots\leq\lambda_n$ and the $\lambda_j$ are non-negative integers, the Schur polynomial $s_{\boldsymbol{\lambda}}(\textbf{z})$ is defined as
\begin{equation}
\label{eq:jacobi_bialternant_formula}
  s_{\boldsymbol{\lambda}}(\textbf{z})=\det\hspace{-0.8mm}\begin{pmatrix}
    z_1^{\lambda_1+0} & \dots & z_n^{\lambda_1+0} \\
    z_1^{\lambda_2+1} & \dots & z_n^{\lambda_2+1} \\
    \vdots & \ddots & \vdots\\
    z_1^{\lambda_{n-1}+n-2} & \dots & z_n^{\lambda_{n-1}+n-2} \\
    z_1^{\lambda_n+n-1} & \dots & z_n^{\lambda_n+n-1} \\
  \end{pmatrix}/\,\det\hspace{-0.8mm}\begin{pmatrix}
    z_1^{0} & \dots & z_n^{0} \\
    z_1^{1} & \dots & z_n^{1} \\
    \vdots & \ddots & \vdots\\
    z_1^{n-2} & \dots & z_n^{n-2} \\
    z_1^{n-1} & \dots & z_n^{n-1} \\
  \end{pmatrix}.
\end{equation}
This ratio is well-defined when the $z_j$ are all different from each other (i.e.~when the degeneracies are $\textbf{g}=\textbf{1}$), but for higher degeneracies we can consider, similarly as before, the confluent limit of these generalized Vandermonde matrices. This ratio of determinants of generalized Vandermonde determinants is known as the Jacobi's bialternant formula, and it is a specialization of the Weyl character formula for finite dimensional irreducible representations of the special linear Lie algebra. 

In the following discussion, we will present how to establish Prop.~\ref{prop:matrix_det} from the Weyl character formula, without going into details. For the reader who may be unfamiliar with the topics of Lie algebras, the present approach follows the presentation in \cite{Hall_Liegroups}, where the subject is explored more thoroughly. 

The Weyl character formula is a tool to explicitly calculate the character of a finite-dimensional irreducible representation $(\pi_\mu,V_\mu)$ with highest weight $\mu$ of a complex semisimple Lie algebra $\mathfrak{g}$. We recall that the character of the representation $\pi_
\mu$ is a function $\chi_{\pi_\mu}:\mathfrak{g}\to\mathbb{C}$ given by
\begin{equation}
\label{eq:def_character}
  \chi_{\pi_\mu}(X)= \text{tr}\hspace{-0.8mm}\left(e^{\pi_\mu(X)}\right).
\end{equation}
Then, the Weyl character formula asserts that for all elements $H$ of a fixed Cartan subalgebra $\mathfrak{h}$ that do not make the denominator singular, we have that
\begin{equation}
\label{eq:character_formula}
  \chi_{\pi_\mu}(H)=\dfrac{\sum\limits_{w\in W}\det(w)\,e^{\langle w\cdot(\mu+\delta),H\rangle}}{\prod\limits_{\alpha\in R^+}\left(e^{\langle \alpha,H\rangle/2}-e^{-\langle \alpha,H\rangle/2}\right)}.
\end{equation}
Here, $\langle\cdot,\cdot\rangle$ is an inner product that is real on $\mathfrak{k}$, with $\mathfrak{g}=\mathfrak{k}_{\mathbb{C}}$, and invariant under the adjoint action of $\mathfrak{k}$. Moreover, $W$ is the Weyl group of the root system $R$ of $\mathfrak{g}$ relative to $\mathfrak{h}$, and $\delta$ is the half sum of the positive roots $R^+$, relative to a base $\Delta$.

Apart from all the technical details, the definition of the character in Eq.~\eqref{eq:def_character} immediately shows the relationship of this formalism of Lie algebras representation theory to the calculation of partition functions. In fact, looking at  Eq.~\eqref{eq:def_character} one can identify $\pi_{\mu}(X)$ with the Hamiltonian of a physical system, by carefully choosing the Lie algebra $\mathfrak{g}$ and the representation $\pi_\mu$, and then the character $\chi_{\pi_\mu}(X)$ is simply the trace of the exponential of the Hamiltonian, i.e.~the partition function in statistical mechanics. The Weyl character formula then allows to shift from a sum over the weights of the representation in Eq.~\eqref{eq:def_character}, into a sum over the Weyl group elements in Eq.~\eqref{eq:character_formula}.

In the present case, i.e.~Eq.~\eqref{eq:def_partition_function_1}, where for simplicity we set $\textbf{g}=\textbf{1}$, we can choose the Lie algebra to be $\mathfrak{g}=\mathfrak{sl}_L(\mathbb{C})$, corresponding to the root system $A_{L-1}$. Here, one can check that the Cartan subalgebra $\mathfrak{h}$ is isomorphic to the space $\mathbb{C}^L$ where the vector components add up to 0, with the inner product being the standard one on $\mathbb{C}^L$. Under this identification, the roots can be seen to be $\alpha_{j,k}\equiv e_j-e_k$ for $j\neq k$, where $\{e_1,\dots e_L\}$ is the standard orthonormal basis of $\mathbb{C}^L$. If we choose a base of the roots to be $\Delta=\{\alpha_{1,2},\,\alpha_{2,3},\,\dots\,\alpha_{L-1,L}\}$, then the positive roots $R^+$ are the $\alpha_{j,k}$ with $j<k$. One can quickly check then that the Weyl group is isomorphic to the permutation group $S_L$ acting on the components of $\mathbb{C}^L$. 

For this Lie algebra, and choosing the trivial representation $\mu=0$, one can see that the Weyl character formula is simply the formula for the determinant of an ordinary Vandermonde matrix, as already commented in \cite{Hall_Liegroups}. With similar calculations, one can study the irreducible representation of $\mathfrak{sl}_L(\mathbb{C})$ associated with the dominant integral weight $\mu=\frac{N}{L}\left(\alpha_{1,L}+\alpha_{2,L}+\dots+\alpha_{L-1,L}\right)$, and in the end one obtains that Eq.~\eqref{eq:character_formula} is exactly equivalent to Eq.~\eqref{eq:determinant_part_func} for non-degenerate energy levels, apart from a constant proportionality factor.

\section{The correlation functions}
\label{sec:corr_funcs}

\subsection{Occupation numbers}

We can now calculate the occupation number for the energy level $E_k$ in this system, which is given by
\begin{equation}
\label{eq:def_occupation_numbers}
  \langle n_k\rangle(N;\,\textbf{g};\,\textbf{z})\equiv -\frac{1}{\beta \,\mathcal{Z}(N;\,\textbf{g};\,\textbf{z})}\frac{\partial}{\partial E_k}\mathcal{Z}(N;\,\textbf{g};\,\textbf{z})=\frac{1}{\mathcal{Z}(N;\,\textbf{g};\,\textbf{z})} \,z_k\frac{\partial }{\partial z_k} \,\mathcal{Z}(N;\,\textbf{g};\,\textbf{z}).
\end{equation}
We will refer to this occupation number simply as $\langle n_k\rangle$ when there is no confusion about its arguments. Moreover, we can define the variance in the occupation numbers as 
\begin{equation}
\label{eq:def_variance}
  \sigma^2_{n_k}\equiv\langle n_k^2\rangle-\langle n_k\rangle^2=z_k\frac{\partial }{\partial z_k}\,\langle n_k\rangle.
\end{equation}
Although not immediately apparent, these occupation numbers are invariant under a shift of the energy levels $E_i\mapsto E_i+\Delta E$. This can be seen from Eq.~\eqref{eq:def_partition_function_1}, where it is apparent that under this shift, the partition function transforms as $\mathcal{Z}\mapsto e^{-\beta N\Delta E}\mathcal{Z}$, which means, by Eq.~\eqref{eq:def_occupation_numbers}, that $\langle n_k\rangle\mapsto\langle n_k\rangle$. Moreover, even if it is not apparent from this formula, we clearly have from Eq.~\eqref{eq:def_partition_function_1} that the occupation numbers sum to $N$
\begin{equation}
\label{eq:sum_occupations}
  \sum_{i=1}^L\langle n_i\rangle=N.
\end{equation}
It turns out that there are some remarkably simple formulas for $\langle n_k\rangle$ and $\sigma^2_{n_k}$ in terms of partition functions.

\prop
\label{prop:occupation_numbers}
{\em
We can recast Eq.~\eqref{eq:def_occupation_numbers} as
\begin{equation}
\label{eq:occupation_number_formula}
  \langle n_k\rangle=g_k\ \frac{z_k\,\mathcal{Z}(N-1;\,\textbf{g}^{+1}_{k};\,\textbf{z})}{\mathcal{Z}(N;\,\textbf{g};\,\textbf{z})}=g_k\left( \frac{\mathcal{Z}(N;\,\textbf{g}^{+1}_{k};\,\textbf{z})}{\mathcal{Z}(N;\,\textbf{g};\,\textbf{z})}-1\right).
\end{equation}
where $\textbf{g}^{+1}_{k}=(g_1,\dots g_k+1,\dots g_L)$. The variance of these occupation numbers then takes the form
\begin{equation}
\label{eq:variance_occupations}
  \sigma^2_{n_k}=\langle n_k\rangle\left(1+\langle n_k\rangle\Bigl|_{\substack{N-1\\g_k+1}}-\langle n_k\rangle\right)=\left(\langle n_k\rangle \Bigl|_{\substack{ \vphantom{1} \\g_k+1}}-\langle n_k\rangle\right)\Bigl(g_k+\langle n_k\rangle\Bigr),
\end{equation}
where $\langle n_k\rangle\Bigl|_{\substack{N-1\\g_k+1}}$ is a shorthand for $\langle n_k\rangle(N-1;\,\textbf{g}^{+1}_{k};\,\textbf{z})$, and similarly for $\langle n_k\rangle \Bigl|_{\substack{ \vphantom{1} \\g_k+1}}$.
}

Thus, the occupation number $\langle n_k\rangle$ can be calculated from the ratio of a partition function with one more degeneracy in the level $E_k$ and possibly one less total particle, with an ordinary partition function. On a computational point of view, the main advantage of Eq.~\eqref{eq:occupation_number_formula} over Eq.~\eqref{eq:def_occupation_numbers} lies in the fact that the former does not require the knowledge of the functional dependence of the partition function on $z_k$. If one is given a numerical value for the energy levels $\textbf{E}$, one can use Eq.~\eqref{eq:occupation_number_formula} to compute the occupation numbers from the numerical value of the partition function, which in turn can be calculated efficiently via Eqs.~\eqref{eq:iterative_part_func_dual} or \eqref{eq:iterative_part_func_2}. Instead, Eq.~\eqref{eq:def_occupation_numbers} would require the knowledge of the functional dependence on the partition function on the energy levels, taking a derivative and only then evaluating the expression on the numerical values of $\textbf{E}$, which is more computationally expensive.

\begin{figure}
  \captionsetup{width= 0.9\textwidth, font=footnotesize}
  \centering
  \begin{subfigure}[c]{0.45\textwidth}
    \includegraphics[width=\textwidth]{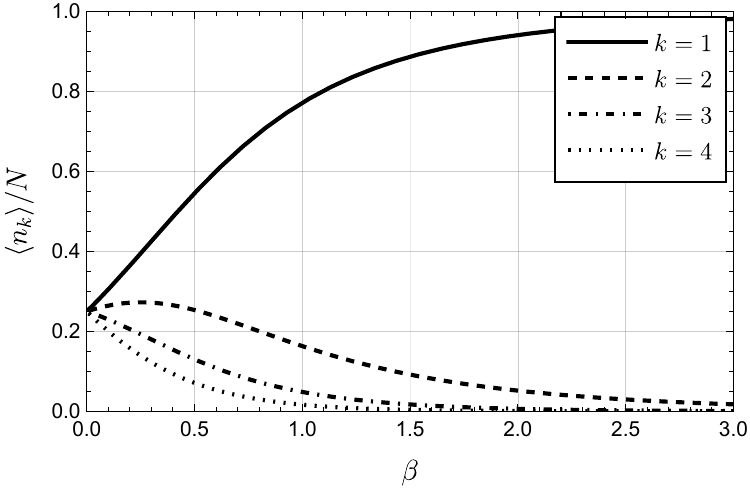} 
  \end{subfigure}\hspace{0.5cm}
  \begin{subfigure}[c]{0.45\textwidth}
    \includegraphics[width=\textwidth]{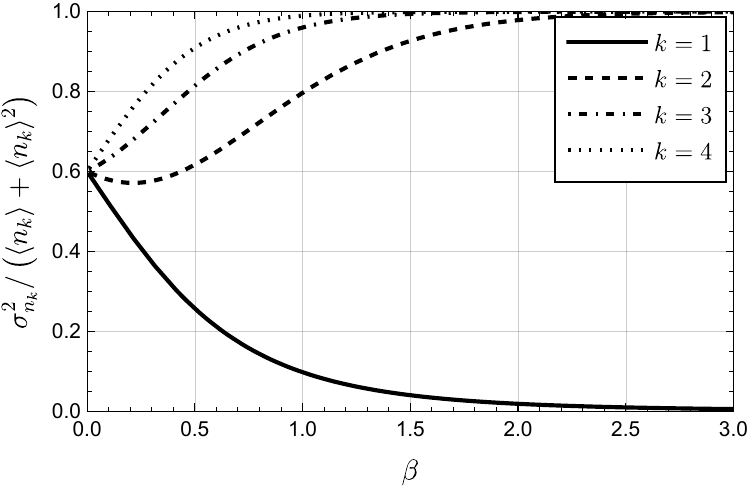} 
  \end{subfigure}
  \caption{In this system we have $N=3$, $L=4$, $\textbf{E}=(0,1,2,3)$ and $\textbf{g}=(1,1,1,1)$. On the left, we plot the occupation numbers of the energy levels $\langle n_k\rangle$ as a function of $\beta$, normalized in units of $N$. On the right, we plot the variance of these levels $\sigma_{n_k}^2$ as a function of $\beta$, normalized in units of the grand-canonical variance $\langle n_k\rangle+\langle n_k\rangle^2$.}
  \label{fig:occupation_and_variance}
\end{figure}

As an example, in Fig.~\ref{fig:occupation_and_variance} we plot the numerical results of a system of 3 bosons in 4 equispaced non-degenerate energy levels. We plot the fraction of bosons in each energy level as function of $\beta$, and we notice that for small $\beta$ (high temperature) the fraction of particles in each energy level is the same, whereas for high $\beta$ (low temperature) the ground state hosts the totality of the particles. This behavior is of course consistent with the equipartion of energy for high temperatures and Bose-Einstein condensation for low temperatures, as we will be able to comment in the next section. We also plot the variance in the the occupation numbers of the energy levels, normalized with the grand-canonical variance $\langle n_k\rangle+\langle n_k\rangle^2$.
 
\begin{proof}\textit{of Prop.~\ref{prop:occupation_numbers}.}
Eq.~\eqref{eq:occupation_number_formula} is an immediate consequence of Eq.~\eqref{eq:partition_function_1}, combined with the following differential equations for the Lauricella function

\begin{equation}
\label{eq:differential_eq_lauricella_1}
  \frac{\partial}{\partial x_i}F_{D}^{(n)}(a;\,\textbf{b};\,c;\,\textbf{x})=\frac{a\,b_i}{c}F_{D}^{(n)}(a+1;\,b_1,\dots b_i+1,\dots b_n;\,c+1;\textbf{x}),
\end{equation}
\begin{equation}
\label{eq:differential_eq_lauricella_2}
  x_i\frac{\partial}{\partial x_i}F_{D}^{(n)}(a;\,\textbf{b};\,c;\,\textbf{x})=b_i\left(F_{D}^{(n)}(a;\,b_1,\dots b_i+1,\dots b_n;\,c;\,\textbf{x})-F_{D}^{(n)}(a;\,\textbf{b};\,c;\,\textbf{x})\right).
\end{equation}
One just has to check that the limit $\varepsilon\to0$ and the derivatives wrt to the variables $\textbf{z}$ commute. This is immediately obvious from the expansion in Eq.~\eqref{eq:finite_sum_lauricella} applied to Eq.~\eqref{eq:partition_function_1}, where, before taking the limit $\varepsilon\to0$, we see that the product of the binomial and the Lauricella function in Eq.~\eqref{eq:partition_function_1} is a polynomial in the entries $\textbf{z}$ and $\varepsilon$. For this class of functions the interchange between limit and derivative is well-justified. 


Now, with the knowledge of Eq.~\eqref{eq:differential_eq_lauricella_1}, we can directly compute the first part of Eq.~\eqref{eq:occupation_number_formula}, as
\begin{equation}
\begin{split}
  \mathcal{Z}(N;\, \textbf{g};\,\textbf{z})\ \langle n_k\rangle  &=z_k\frac{\partial}{\partial z_k}\mathcal{Z}(N;\,\textbf{g};\,\textbf{z})\\
  &=z_k\frac{\partial}{\partial z_k} \lim_{\varepsilon\to0}\binom{N-1-\varepsilon}{N}\,F_D^{(L)}(-N;\,\textbf{g};\,-N+1+\varepsilon;\,\textbf{z})\\
  &=z_k\lim_{\varepsilon\to0}\binom{N-1-\varepsilon}{N}\,\frac{-N\, g_k}{-N+1+\varepsilon}\,F_D^{(L)}(-N+1;\,\textbf{g}^{+1}_{k};\,-N+2+\varepsilon;\,\textbf{z})\\
  &=g_k \,z_k\lim_{\varepsilon\to0}\binom{(N-1)-1-\varepsilon}{N-1}\,F_D^{(L)}(-(N-1);\,\textbf{g}^{+1}_{k};\,-(N-1)+1+\varepsilon;\,\textbf{z})\\
  &=g_k \,z_k\,\mathcal{Z}(N-1;\,\textbf{g}^{+1}_{k};\,\textbf{z}).
\end{split}
\end{equation}
Very similarly, we can use Eq.~\eqref{eq:differential_eq_lauricella_2} to conclude that
\begin{equation}
\begin{split}
  \mathcal{Z}(N;\, \textbf{g};\,\textbf{z})\ \langle n_k\rangle  &=z_k\frac{\partial}{\partial z_k}\mathcal{Z}(N;\,\textbf{g};\,\textbf{z})\\
  &=z_k\frac{\partial}{\partial z_k} \lim_{\varepsilon\to0}\binom{N-1-\varepsilon}{N}\,F_D^{(L)}(-N;\,\textbf{g};\,-N+1+\varepsilon;\,\textbf{z})\\
  &=g_k\lim_{\varepsilon\to0}\binom{N-1-\varepsilon}{N}\left(F_D^{(L)}(-N;\,\textbf{g}^{+1}_{k};\,-N+1+\varepsilon;\,\textbf{z})-F_D^{(L)}(-N;\,\textbf{g};\,-N+1+\varepsilon;\,\textbf{z})\right)\\
  &=g_k \Bigl(\mathcal{Z}(N;\,\textbf{g}^{+1}_{k};\,\textbf{z})-\mathcal{Z}(N;\,\textbf{g};\,\textbf{z})\Bigr),
\end{split}
\end{equation}
which establishes the second part of Eq.~\eqref{eq:occupation_number_formula}.

The first part of Eq.~\eqref{eq:variance_occupations} is very similarly a consequence of Eq.~\eqref{eq:occupation_number_formula}, where we calculate the derivative in Eq.~\eqref{eq:def_variance} via the differential equation in Eq.~\eqref{eq:differential_eq_lauricella_1}:
\begin{equation}
\begin{split}
  \sigma_{n_k}^2&=z_k\frac{\partial }{\partial z_k}\langle n_k\rangle=z_k\frac{\partial }{\partial z_k}\left(g_k\, \frac{z_k\,\mathcal{Z}(N-1;\,\textbf{g}^{+1}_{k};\,\textbf{z})}{\mathcal{Z}(N;\,\textbf{g};\,\textbf{z})}\right)\\
  &=g_k\,\frac{z_k\,\mathcal{Z}(N-1;\,\textbf{g}^{+1}_{k};\,\textbf{z})}{\mathcal{Z}(N;\,\textbf{g};\,\textbf{z})}+g_k(g_k+1)\,\frac{z_k^2\,\mathcal{Z}(N-2;\,\textbf{g}^{+2}_{k};\,\textbf{z})}{\mathcal{Z}(N;\,\textbf{g};\,\textbf{z})}-g_k^2\,\frac{z_k^2\,\mathcal{Z}(N-1;\,\textbf{g}^{+1}_{k};\,\textbf{z})^2}{\mathcal{Z}(N;\,\textbf{g};\,\textbf{z})^2}\\
  &=\langle n_k\rangle(N;\,\textbf{g};\,\textbf{z})+\langle n_k\rangle(N-1;\,\textbf{g}^{+1}_{k};\,\textbf{z})\ \langle n_k\rangle(N;\,\textbf{g};\,\textbf{z})-\langle n_k\rangle(N;\,\textbf{g};\,\textbf{z})^2.
\end{split}
\end{equation}
Very similarly, we can use Eq.~\eqref{eq:differential_eq_lauricella_2} to conclude that
\begin{equation}
\begin{split}
  \sigma_{n_k}^2&=z_k\frac{\partial }{\partial z_k}\langle n_k\rangle=z_k\frac{\partial }{\partial z_k}\left(g_k\, \frac{\mathcal{Z}(N;\,\textbf{g}^{+1}_{k};\,\textbf{z})}{\mathcal{Z}(N;\,\textbf{g};\,\textbf{z})}\right)\\
  &=g_k(g_k+1)\,\frac{\mathcal{Z}(N;\,\textbf{g}^{+2}_{k};\,\textbf{z})-\mathcal{Z}(N;\,\textbf{g}^{+1}_{k};\,\textbf{z})}{\mathcal{Z}(N;\,\textbf{g};\,\textbf{z})}-g_k^2\,\frac{\mathcal{Z}(N;\,\textbf{g}^{+1}_{k};\,\textbf{z})\left(\mathcal{Z}(N;\,\textbf{g}^{+1}_{k};\,\textbf{z})-\mathcal{Z}(N;\,\textbf{g};\,\textbf{z})\right)}{\mathcal{Z}(N;\,\textbf{g};\,\textbf{z})^2}\\
  &=g_k\,\frac{\mathcal{Z}(N;\,\textbf{g}^{+1}_{k};\,\textbf{z})}{\mathcal{Z}(N;\,\textbf{g};\,\textbf{z})}\Bigl(\langle n_k\rangle(N;\,\textbf{g}^{+1}_{k};\,\textbf{z})-\langle n_k\rangle(N;\,\textbf{g};\,\textbf{z})\Bigr)\\
  &=\Bigl(\langle n_k\rangle(N;\,\textbf{g};\,\textbf{z})+g_k\Bigr)\Bigl(\langle n_k\rangle(N;\,\textbf{g}^{+1}_{k};\,\textbf{z})-\langle n_k\rangle(N;\,\textbf{g};\,\textbf{z})\Bigr),
\end{split}
\end{equation}
which establishes the second part of Eq.~\eqref{eq:variance_occupations}.
\end{proof}

\subsection{Higher order correlation functions}

While the occupation numbers represent the 1-point correlation functions of the theory, it is also easy to calculate higher order correlation functions, which are defined as follows
\begin{equation}
\label{eq:higher_order_corr}
  \langle n_1^{j_1}\dots n_L^{j_L}\rangle\equiv\frac{1}{\mathcal{Z}(N;\,\textbf{g};\,\textbf{z})}\left(z_1\frac{\partial}{\partial z_1}\right)^{j_1}\dots \left(z_L\frac{\partial}{\partial z_L}\right)^{j_L}\mathcal{Z}(N;\,\textbf{g};\,\textbf{z}),
\end{equation}
with $(j_1,\dots j_L)$ being a tuple of non-negative integers, and where we again suppressed the arguments of the correlation function for notational efficiency. 

It is also useful to introduce the correlation function $\langle n_1^{\xunderline{j_1}}\dots n_L^{\xunderline{j_L}}\rangle$, where $a^{\xunderline{k}}$ is the falling factorial
\begin{equation}
  a^{\xunderline{k}}\equiv\prod_{j=0}^{k-1}(a-j)=\frac{\Gamma(a+1)}{\Gamma(a-k+1)}=(a-k+1)^{\xoverline{k}}.
\end{equation}
This new correlation function can be related to the more standard correlation function via
\begin{equation}
  \label{eq:corr_func_poch}
  \langle n_1^{\xunderline{j_1}}\dots n_L^{\xunderline{j_L}}\rangle=\sum_{\ell_1=0}^{j_1}\dots \sum_{\ell_L=0}^{j_L} (-1)^{j_1-\ell_1}\stirling{j_1}{\ell_1} \dots (-1)^{j_L-\ell_L} \stirling{j_L}{\ell_L} \,\langle n_1^{\ell_1}\dots n_L^{\ell_L}\rangle,
\end{equation}
where $\stirling{n}{m}$ is the unsigned Stirling number of the first kind. Conversely, one can calculate the standard correlation function via
\begin{equation}
  \langle n_1^{j_1}\dots n_L^{j_L}\rangle=\sum_{\ell_1=0}^{j_1}\dots \sum_{\ell_L=0}^{j_L} \sstirling{j_1}{\ell_1}\dots \sstirling{j_L}{\ell_L} \,\langle n_1^{\xunderline{\ell_1}}\dots n_L^{\xunderline{\ell_L}}\rangle,
\end{equation}
where $\sstirling{n}{m}$ is the Stirling number of the second kind.

\prop
\label{prop:correlation_funcs}
{\em 
The higher order correlation functions can be expressed as such
\begin{equation}
  \langle n_1^{\xunderline{j_1}}\dots n_L^{\xunderline{j_L}}\rangle=\frac{g_1^{\xoverline{j_1}}\dots g_L^{\xoverline{j_L}}\,z_1^{j_1}\dots z_L^{j_L}\, \mathcal{Z}(N-j_1-\dots-j_L;\,g_1+j_1,\,\dots\, g_L+j_L;\,\textbf{z})}{\mathcal{Z}(N;\,\textbf{g};\,\textbf{z})}.
\end{equation}
}

This equation represents the natural generalization of Eq.~\eqref{eq:occupation_number_formula} to higher order correlation functions. If the total of the weights $j_1+\dots+j_L$ is strictly greater than $N$, we have that the correlation function $\langle n_1^{\xunderline{j_1}}\dots n_L^{\xunderline{j_L}}\rangle$ is vanishing.

\begin{proof}\textit{of Prop.~\ref{prop:correlation_funcs}.}
The proof of this proposition follows almost exactly as the proof of Prop.~\ref{prop:occupation_numbers}, by employing the differential equation in Eq.~\eqref{eq:differential_eq_lauricella_1} repeteadly.

The only difference is that now when dealing with higher order correlation functions, one would like to move all the partial derivative in Eq.~\eqref{eq:higher_order_corr} wrt to the variables $z_1, \dots z_L$ to act on the partition function, but there are the the variables that multiply the derivative in the way. To solve this, one can recall the combinatorial formula
\begin{equation}
\label{eq:combinatorics_derivative}
  \left(x\frac{d}{dx}\right)^n f(x)=\sum_{\ell=0}^n \sstirling{n}{\ell} \,x^\ell \left(\frac{d}{dx}\right)^\ell f(x),
\end{equation}
that holds for any non-negative integer value of $n$. Thus, by combining Eqs.~\eqref{eq:higher_order_corr} and \eqref{eq:corr_func_poch} with \eqref{eq:combinatorics_derivative}, we obtain that 
\begin{equation}
  \langle n_1^{\xunderline{j_1}}\dots n_L^{\xunderline{j_L}}\rangle= \frac{1}{\mathcal{Z}(N;\,\textbf{g};\,\textbf{z})}\,z_1^{j_1}\left(\frac{\partial}{\partial z_1}\right)^{j_1}\dots \,z_L^{j_L}\left(\frac{\partial}{\partial z_L}\right)^{j_L}\mathcal{Z}(N;\,\textbf{g};\,\textbf{z}),
\end{equation}
which readily implies the desired result.
\end{proof}

\section{Some limits of the canonical bosonic statistics}
\label{sec:limits}

\subsection{Many particles limit and the Bose-Einstein statistics}
From the formula in Eq.~\eqref{eq:occupation_number_formula} we can calculate several interesting limits, for example the many particles limit $N\to\infty$. 

\prop
\label{prop:many_particles}
{\em 
If we suppose that the energy levels are ordered as $E_1<E_2<\cdots<E_L$, then we have that
\begin{equation}
  \lim_{N\to\infty}\langle n_1\rangle\sim N,
\end{equation}
\begin{equation}
  \lim_{N\to\infty}\langle n_k\rangle=\frac{g_k}{e^{\beta(E_k-E_1)}-1},\quad \forall k>1.
\end{equation}}

Here, $\sim$ denotes an asymptotic equivalence, where by that we simply mean that the ratio of the two functions approaches $1$ in the appropriate limit. 

This proposition has an immediate physical interpretation: in the limit $N\to\infty$ the ground level $E_1$ acts as a reservoir of particles (since there is an infinite amount of them in that level), and dictates that the statistics for the particles that leak out into the excited levels is the grand-canonical Bose-Einstein, with chemical potential $\mu=E_1$. Even though the probability of finding a particle in the ground level (which is the ratio $\langle n_1\rangle/N$) approaches 1 in the limit $N\to\infty$, the occupation number  in the excited levels approaches a non-zero value. 

The proposition also highlights the well-known property of bosons of having this sort of ``group behavior'', where they tend to occupy the same energy level (the ground state) when they are numerous. This feature is true even in absence of forces of interaction between the bosons, as this is the scenario here considered, and it is just based on the properties of the statistics. Another way to see this fact is to notice that the absence of a group behaviour would happen if the occupation numbers were a homogeneous function of $N$ of degree 1, as it happens with the canonical Maxwell-Boltzmann statistics, but this is not the case here.

\begin{figure}
  \captionsetup{width= 0.9\textwidth, font=footnotesize}
  \centering
  \includegraphics[width=0.45\textwidth]{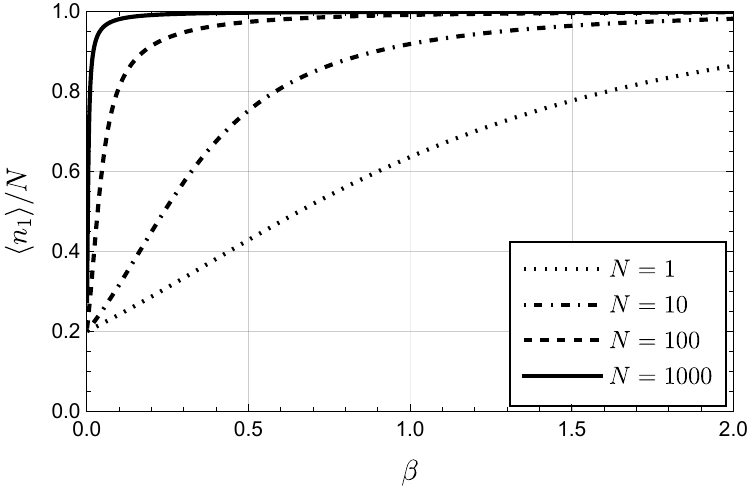}
  
  \caption{In this system we have  $L=5$, $\textbf{E}=(0,1,2,3,4)$ and $\textbf{g}=(1,1,1,1,1)$. We plot the occupation numbers of the ground state $\langle n_1\rangle$ as a function of $\beta$ for different values of $N$, normalized in units of the latter.}
  \label{fig:N_dependence}
\end{figure}

In Fig.~\ref{fig:N_dependence} we plot the fraction of particles in the ground state in the case of a very simple system. We can see that increasing values of $N$ lead to a sharper profile of the occupation number, and in the limit $N\to\infty$, we will have the totality of particles in the ground state for all values of $\beta$.

\begin{proof}\textit{of Prop.~\ref{prop:many_particles}.}
The proof of this fact is immediate from the following limits (for any integer $k\geq0$):
\begin{equation}
  \lim_{N\to\infty}\,\lim_{\varepsilon\to0}\,F_D^{(n)}(-N+\varepsilon;\,\textbf{b};\,-N-k+\varepsilon;\,\textbf{x})=F_D^{(n)}(a;\,\textbf{b};\,a;\,\textbf{x})=\prod (1-\textbf{x})^{-\textbf{b}},
\end{equation}
\begin{equation}
  \lim_{N\to\infty}\binom{N+k}{N}\sim \frac{N^k}{k!}.
\end{equation}
Using Eq.~\eqref{eq:partition_function_2}, which is more suited than Eq.~\eqref{eq:partition_function_1} to calculate this limit, we find that the partition function has the following asymptotic expansion:
\begin{equation}
\begin{split}
  \lim_{N\to\infty}\mathcal{Z}(N;\,\textbf{g};\,\textbf{z})&\sim e^{-\beta N E_1}\left(\frac{N^{g_1-1}}{(g_1-1)!}\prod(1-\textbf{z}_{(1)})^{-\textbf{g}_{(1)}}+\sum_{i=2}^L\frac{N^{g_i-1}}{(g_i-1)!}\prod(1-\textbf{z}_{(i)})^{-\textbf{g}_{(i)}}\ e^{-\beta N (E_i-E_1)}\right)\\
  &\sim e^{-\beta N E_1}\frac{N^{g_1-1}}{(g_1-1)!}\prod(1-\textbf{z}_{(1)})^{-\textbf{g}_{(1)}}.
\end{split}
\end{equation}
The limits of the occupation numbers are then easily obtained as
\begin{equation}
\begin{split}
  \lim_{N\to\infty}\frac{\langle n_1\rangle}{N}&=\lim_{N\to\infty}\frac{g_1 }{N}\, \frac{e^{-\beta E_1}\ \mathcal{Z}(N-1;\,g_1+1,g_2,\dots g_L;\,\textbf{z})}{\mathcal{Z}(N;\,\textbf{g};\,\textbf{z})}\\
  &=\lim_{N\to\infty} \frac{g_1\, e^{-\beta E_1}}{N}\left[e^{-\beta(N-1)E_1}\frac{(N-1)^{g_1}}{g_1!}\prod(1-\textbf{z}_{(1)})^{-\textbf{g}_{(1)}}\right]\left[e^{-\beta NE_1}\frac{N^{g_1-1}}{(g_1-1)!}\prod(1-\textbf{z}_{(1)})^{-\textbf{g}_{(1)}}\right]^{-1}\\
  &= 1,
\end{split}
\end{equation}
and $\forall k>1$ as 
\begin{equation}
\begin{split}
  \lim_{N\to\infty}\langle n_k\rangle&=\lim_{N\to\infty}g_k \, \frac{e^{-\beta E_k}\ \mathcal{Z}(N-1;\,g_1,\dots g_k+1,\dots g_L;\,\textbf{z})}{\mathcal{Z}(N;\,\textbf{g};\,\textbf{z})}\\
  &=\lim_{N\to\infty} g_k \ e^{-\beta E_k}\left[e^{-\beta(N-1)E_1}\frac{(N-1)^{g_1-1}}{(g_1-1)!}(1-z_k/z_1)^{-(g_k+1)}\right]\left[e^{-\beta NE_1}\frac{N^{g_1-1}}{(g_1-1)!}(1-z_k/z_1)^{-g_k}\right]^{-1}\\
  &= \frac{g_k}{e^{\beta(E_k-E_1)}-1}.
\end{split}
\end{equation}
\end{proof}

\subsection{Universal finite $N$ corrections to the Bose-Einstein statistics}

While it is comforting that the canonical statistics reproduces correctly the Bose-Einstein distribution in the large $N$ limit, this approach also offers a straightforward way to calculate perturbative corrections to the classical result. 

In particular, there are some non-trivial corrections to the Bose-Einstein statistics of the excited energy states if the ground state has degeneracy $g_1>1$, and these corrections are expressed in an asymptotic series in powers of $1/N$, as $N\to\infty$. In the following proposition we present the precise form of this expansion for the occupations $\langle n_k\rangle$ of the excited states (the occupation of the ground state can then be inferred from Eq.~\eqref{eq:sum_occupations}). The asymptotic expansion is presented as a rational function of $1/N$, since in this way there are only a finite number of terms, with the powers of $1/N$ in the numerator and denominator of the rational function ranging from $(1/N)^0$ to $(1/N)^{g_1-1}$.

\prop
\label{prop:many_particles_2}
{\em 
If we suppose that the energy levels are ordered as $E_1<E_2<\cdots<E_L$, then we have that
\begin{equation}
\label{eq:all_N_corrections}
  \lim_{N\to\infty}\langle n_k\rangle\sim\frac{g_k}{z_1/z_k-1}\left\{\dfrac{\sum\limits_{j=0}^{g_1-1}N^{-j}\,\sum\limits_{\ell=0}^j \stirling{g_1-\ell-1}{g_1-j-1} (g_1-1)^{\xunderline{\ell}}\sum\limits_{\substack{\textbf{m}\geq0\\\sum\textbf{m}=\ell}} \prod\left[\binom{\textbf{g}^{+1}_{k,(1)}+\textbf{m}-1}{\textbf{m}}\left(\frac{\textbf{z}_{(1)}}{\textbf{z}_{(1)}-1}\right)^{\textbf{m}}\right]}{\sum\limits_{j=0}^{g_1-1}N^{-j}\,\sum\limits_{\ell=0}^j  \stirling{g_1-\ell}{g_1-j} (g_1-1)^{\xunderline{\ell}}\sum\limits_{\substack{\textbf{m}\geq0\\\sum\textbf{m}=\ell}} \prod\left[\binom{\textbf{g}_{(1)}+\textbf{m}-1}{\textbf{m}}\left(\frac{\textbf{z}_{(1)}}{\textbf{z}_{(1)}-1}\right)^{\textbf{m}}\right]}\right\},\quad\forall k>1.
\end{equation}
} 

\corollary
\label{cor:first_corr}
{\em 
If the degeneracy of the ground state is $g_1>1$, there is a non-vanishing $1/N$ correction to the Bose-Einstein statistics that takes the form
\begin{equation}
\label{eq:first_correction}
  \lim_{N\to\infty}\langle n_k\rangle\sim\frac{g_k}{e^{\beta(E_k-E_1)}-1}\left(1+\frac{g_1-1}{e^{\beta(E_1-E_k)}-1} \,\frac{1}{N}\right),\quad \forall k>1.
\end{equation}
}

Eq.~\eqref{eq:first_correction} is a remarkably simple formula that shows a ``universal form'' of the first perturbative correction in powers of $1/N$ to the Bose-Einstein statistics in case the ground state has degeneracy $g_1>1$. This is a first signal of how the degeneracy of the ground state plays a non-trivial role in the statistics of bosons for finite $N$. We will observe this phenomenon again in Prop.~\ref{prop:low_temp} when looking at the Bose-Einstein condensation. 

\begin{figure}
  \captionsetup{width= 0.9\textwidth, font=footnotesize}
  \centering
  \begin{subfigure}[c]{0.45\textwidth}
    \includegraphics[width=\textwidth]{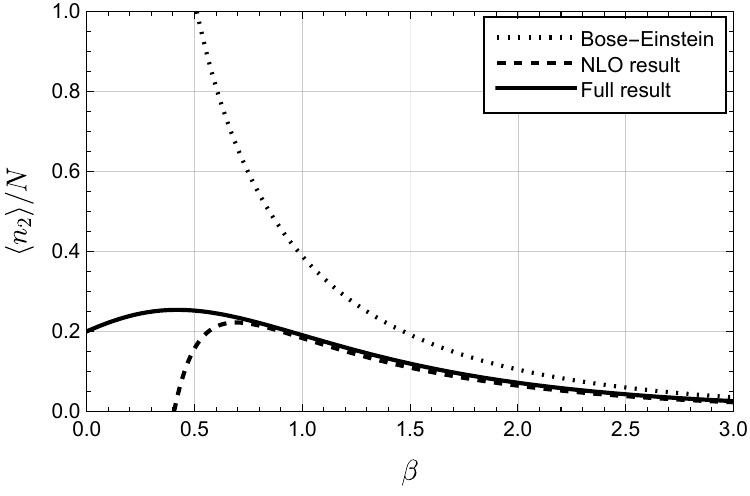} 
  \end{subfigure}\hspace{0.5cm}
  \begin{subfigure}[c]{0.45\textwidth}
    \includegraphics[width=\textwidth]{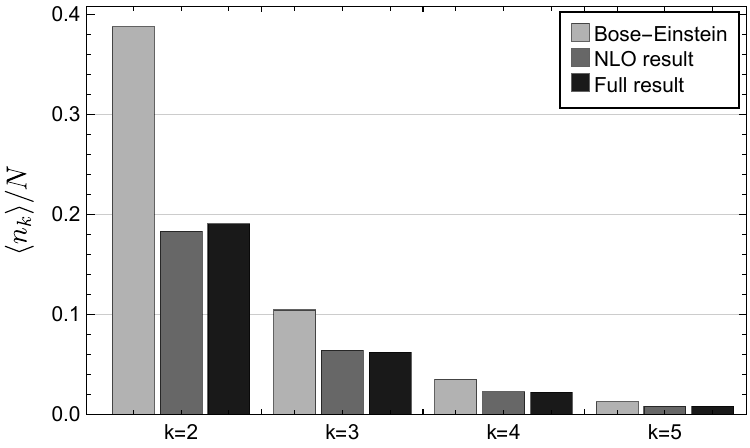} 
  \end{subfigure}
  \caption{In this system we have $N=3$, $L=5$, $\textbf{E}=(0,1,2,3,4)$ and $\textbf{g}=(2,2,2,2,2)$. On the left, we plot the occupation numbers of the first excited level $\langle n_2\rangle$ as a function of $\beta$, normalized in units of $N$. There, we compare the Bose-Einstein limit and the NLO correction (Eq.~\eqref{eq:first_correction}) with the full numerical result. On the right, we fix $\beta=1$ and similarly compare these three different formulas for the occupation numbers, by showing the results of $\langle n_k\rangle$ for the four excited energy levels.}
  \label{fig:NLO_graphs}
\end{figure}

In Fig.~\ref{fig:NLO_graphs} we plot the Bose-Einstein approximation and first perturvative correction to the canonical statistics in the case of a very simple system. In this case we have 3 bosons in 5 equispaced doubly-degenerate energy levels, so we can apply Cor.~\ref{cor:first_corr}, since the ground state is degenerate. We can see that even if $N=3$ is not a very large value of the parameter as $N\to\infty$, the first perturbative correction provides a drastic improvement with respect to the simple Bose-Einstein approximation.

\begin{proof}\textit{of Prop.~\ref{prop:many_particles_2}.}
The proof of this proposition is very similar to the proof of Prop.~\ref{prop:many_particles}, so we sketch the ideas without giving all the details of the calculations. The difference is that this time we expand the functions at all orders in $1/N$, again disregarding any exponentially suppressed contributions.

We recall the following expansion of the binomial coefficients in terms of unsigned Stirling numbers of the first kind:
\begin{equation}
  \binom{N+m}{m}=\sum_{j=0}^m  \stirling{m+1}{j+1}\frac{N^j}{m!},\quad \binom{N+m-1}{m}=\sum_{j=0}^m  \stirling{m}{j}\frac{N^j}{m!}.
\end{equation}
We now plug these equations for the binomial coefficients inside the Lauricella function in the second line of Eq.~\eqref{eq:partition_function_2}, where we recall our definition of the Lauricella function in Eq.~\eqref{eq:def_lauricella_integer_c}. In order to calculate the partition function in Eq.~\eqref{eq:partition_function_2}, we again disregard all the summands corresponding to the excited energy levels, since they are exponentially suppressed with respect to the ground level contribution as $N\to\infty$. After calculating the partition functions, we plug the result in Eq.~\eqref{eq:occupation_number_formula}, and a few simple manipulations of the sums lead us to Eq.~\eqref{eq:all_N_corrections}.  Eq.~\eqref{eq:first_correction} is then easily derived from Taylor expanding at $1/N$ order.
\end{proof}

If instead the ground state is non-degenerate, i.e.~$g_1=1$, then the first correction to the Bose-Einstein statistics is exponentially suppressed in the large $N$ limit.

\prop{\em
\label{prop:exp_suppr_contr}
If we suppose that the energy levels are ordered as $E_1<E_2<\cdots<E_L$, and $g_1=1$, then we have that
\begin{equation}
\label{eq:exp_suppr}
  \lim_{N\to\infty}\langle n_k\rangle\sim \frac{g_k}{z_1/z_k-1}\left[1-\frac{N^{g_2-1}}{(g_2-1)!}\left(z_2/z_1\right)^{N} \frac{(1-z_2/z_1)^{g_2}}{(1-z_k/z_2)}\prod_{j=3}^L\left(\frac{1-z_j/z_1}{1-z_j/z_2}\right)^{g_j}\right],\quad \forall k>2.
\end{equation}
}
This formula shows that in the case the ground state is non-degenerate, the leading order correction to the Bose-Einstein statistics comes from the the first excited level. Note that this formula holds only for energy levels above the first excited state. 

\begin{figure}
  \captionsetup{width= 0.9\textwidth, font=footnotesize}
  \centering
  \includegraphics[width=0.45\textwidth]{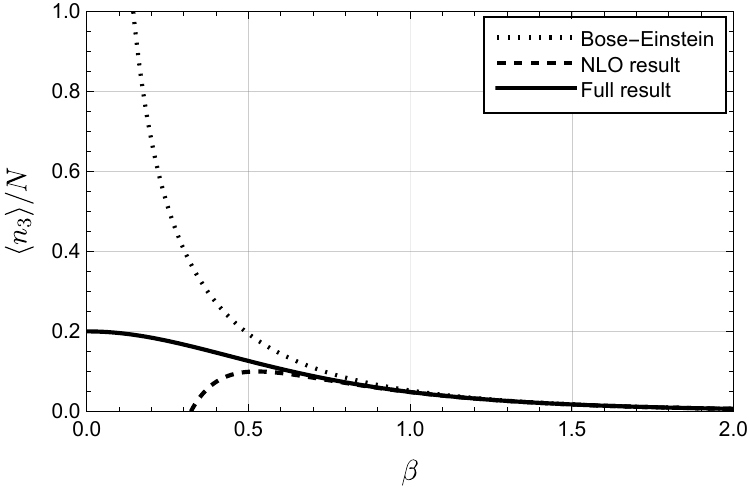}
  
  \caption{In this system we have  $N=3$, $L=5$, $\textbf{E}=(0,1,2,3,4)$ and $\textbf{g}=(1,1,1,1,1)$. We plot the occupation numbers of the second excited level $\langle n_3\rangle$ as a function of $\beta$, normalized in units of $N$. We compare the Bose-Einstein limit and the NLO correction (Eq.~\eqref{eq:exp_suppr}) with the full numerical result.}
  \label{fig:exp_suppr}
\end{figure}

In Fig.~\ref{fig:exp_suppr} we plot the Bose-Einstein approximation and first perturvative correction to the canonical statistics in the case of system similar to the one in Fig.~\ref{fig:NLO_graphs}, with the difference that now the energy levels are non-degenerate, so now we have to apply Prop.~\ref{prop:exp_suppr_contr}. In the end, the improvement given by the perturbative correction in this case is not as significant as it was in the previous system in Fig.~\ref{fig:NLO_graphs}.

\begin{proof}
\textit{of Prop.~\ref{prop:exp_suppr_contr}.} The proof is again very similar to the proof of Prop.~\ref{prop:many_particles}, and one simply expands the partition function in Eq.~\eqref{eq:partition_function_2} to the second summand, i.e.~taking into consideration the leading order correction of the first excited level.

\end{proof}

\subsection{High temperature limit and equipartition of energy}
Alternatively, we can look at the limit of high temperature $\beta\to0$.

\prop
\label{prop:high_temp}
{\em
We have that
\begin{equation}
  \lim_{\beta\to0}\langle n_k\rangle=\frac{g_k}{\sum\limits_{i=1}^Lg_i}\,N.
\end{equation}}

The physical interpretation of this proposition is again very simple, since this is just the equipartition of energy for high temperature. All the energy levels in this limit contain the same amount of particles, weighted by their degeneracy.

\begin{proof}
\textit{of Prop.~\ref{prop:high_temp}.} This can be proven by looking at the definition of the partition function in Eq.~\eqref{eq:def_partition_function_1}, where one can see that the limit $\beta\to0$ corresponds to the limit of every energy level $E_i\to0$, or $z_i\to1$. This means that
\begin{equation}
  \lim_{\beta\to0}\mathcal{Z}(N;\,\textbf{g};\,\textbf{z})=\mathcal{Z}(N;\,{\textstyle\sum}\,\textbf{g};\,1)=\binom{N+\sum\textbf{g}-1}{N},
\end{equation}
which in turn implies immediately the result
\begin{equation}
  \lim_{\beta\to0}\langle n_k\rangle=g_k\,\binom{(N-1)+(\sum\textbf{g}+1)-1}{N-1}/\binom{N+\sum\textbf{g}-1}{N}=\frac{g_k}{\sum \textbf{g}}\,N.
\end{equation}
\end{proof}

\subsection{Low temperature limit and Bose-Einstein condensation}
We can similarly calculate the low temperature limit $\beta\to\infty$.

\prop
\label{prop:low_temp}
{\em
If we suppose that the energy levels are ordered as $E_1<E_2<\cdots<E_L$, then we have that
\begin{equation}
  \lim_{\beta\to\infty}\langle n_1\rangle=N,
\end{equation}
\begin{equation}
\label{eq:be_condens}  \lim_{\beta\to\infty}\langle n_k\rangle\sim g_k\,\frac{N}{N+g_1-1}\,e^{-\beta(E_k-E_1)},\quad \forall k>1.
\end{equation}}

Again, this proposition has a very intuitive physical interpretation, as it precisely describes the phenomenon of Bose-Einstein condensation. The $\frac{N}{N+g_1-1}$ factor is very interesting, because it gives the prediction that the model with a finite number of particles $N$ will be sensitive to the degeneracy of the ground state $g_1$ when undergoing Bose-Einstein condensation. In the limit $N\to\infty$, this factor becomes 1 and the information about $g_1$ is lost.

\begin{proof} 
\textit{of Prop.~\ref{prop:low_temp}.} To prove the limits we start by noticing that
\begin{equation}
  \lim_{\beta\to\infty}z_j/z_i=\lim_{\beta\to\infty}e^{\beta(E_i-E_j)}=
  \begin{dcases}
    \infty\ \ &\text{if }j<i\\
    0\ \ &\text{if }j>i,
  \end{dcases}
\end{equation}
and hence
\begin{equation}
  \lim_{\beta\to\infty}\textbf{z}_{(i)}=\lim_{\beta\to\infty}(z_1/z_i,\,\dots \,z_{i-1}/z_i,\, z_{i+1}/z_i,\,\dots\,z_L/z_i)=(\underset{i-1}{\underbrace{\infty,\, .\,.\,.\,  \infty}},\underset{L-i}{\underbrace{0,\, .\,.\,.\,  0}}).
\end{equation}
This implies, since all the degeneracies satisfy $g_i>0$, that
\begin{equation}
  \lim_{\beta\to\infty}\prod(1-\textbf{z}_{(i)})^{-\textbf{g}_{(i)}}=
  \begin{dcases}
    1\ \ &\text{if }i=1\\
    0\ \ &\text{if }i>1
  \end{dcases}=\delta_{i,1}.
\end{equation}
So we can calculate the limit of the Lauricella functions to be
\begin{equation}
\begin{split}
  &\lim_{\beta\to\infty} \lim_{\varepsilon\to0}F_D^{(L-1)}\hspace{-0.8mm}\left(-N+\varepsilon;\,\textbf{g}_{(i)};\,-N-g_i+1+\varepsilon;\,\textbf{z}_{(i)}\right)\\
  &\quad=\lim_{\beta\to\infty}\,F_D^{(L-1)}\left(-g_i+1;\,\textbf{g}_{(i)};\,-N-g_i+1;\,\frac{\textbf{z}_{(i)}}{\textbf{z}_{(i)}-1}\right)\prod(1-\textbf{z}_{(i)})^{-\textbf{g}_{(i)}}\\
  &\quad=\delta_{i,1}\, F_D^{(L-1)}\Bigl(-g_i+1;\,\textbf{g}_{(i)};\,-N-g_i+1;\,\underset{i-1}{\underbrace{1,\, .\,.\,.\,  1}},\underset{L-i}{\underbrace{0,\, .\,.\,.\,  0}}\Bigr)\\
  &\quad=\delta_{i,1}.
\end{split}
\end{equation}
The last equality is justified in view of the fact that the Lauricella function under consideration is only a finite sum, so amounts to a finite number in the limit $\beta\to\infty$. This means that if $i>1$ the limit is zero by the $\delta_{i,1}$ factor, and if $i=1$ the limit is 1 because the Lauricella function is evaluated at $\textbf{z}_{(1)}=\textbf{0}$, which by means of the identity
\begin{equation}
  F_D^{(n)}(a;\,\textbf{b};\,c;\,\textbf{0})=1,
\end{equation}
yields a factor of 1. This means that the partition function is asymptotically 
\begin{equation}
\begin{split}
  \lim_{\beta\to\infty}\mathcal{Z}(N;\,\textbf{g};\,\textbf{z})&\sim e^{-\beta N E_1}\left[\binom{N+g_1-1}{N}\ \delta_{1,1}+\sum_{i=2}^L\binom{N+g_i-1}{N}\ \delta_{i,1}\ e^{-\beta N (E_i-E_1)}\right]\\
  &\sim e^{-\beta N E_1}\binom{N+g_1-1}{N}.
\end{split}
\end{equation}
Now the occupation number $\langle n_1\rangle$ can be readily calculated as
\begin{equation}
  \lim_{\beta\to\infty}\langle n_1\rangle
  =\lim_{\beta\to\infty}g_1\,e^{-\beta E_1}\left[e^{-\beta(N-1)E_1}\binom{N+g_1-1}{N-1}\right]\left[e^{-\beta N E_1}\binom{N+g_1-1}{N}\right]^{-1}=N.
\end{equation}
And very similarly, we have for every $k>1$
\begin{equation}
\begin{split}
  \lim_{\beta\to\infty}\frac{\langle n_k\rangle}{e^{-\beta(E_k-E_1)}}&=\lim_{\beta\to\infty}\frac{g_k\,e^{-\beta E_k}}{e^{-\beta(E_k-E_1)}}\left[e^{-\beta(N-1)E_1}\binom{N+g_1-2}{N-1}\right]\left[e^{-\beta N E_1}\binom{N+g_1-1}{N}\right]^{-1}\\
  &=g_k\,\frac{N}{N+g_1-1}.
\end{split}
\end{equation}
\end{proof}

\section{The 1D harmonic trap}

\label{sec:harm_osc}

For concreteness, in this section we consider a 1-dimensional simple harmonic oscillator, which can be useful for models of Bose gases in a harmonic trap. Here, the energy levels are equispaced and with degeneracy 1:
\begin{equation}
  E_j\equiv j\,\Delta E,\quad g_j\equiv 1,\quad \forall j\in \{0,\dots L\},
\end{equation}
where $\Delta E>0$, and we will take the limit $L\to\infty$. Before introducing the end result, we recall the q-Pochhammer symbol, which is defined as
\begin{equation}
  (a;q)_n=\prod_{j=0}^{n-1}(1-aq^j),\quad (a;q)_\infty=\lim_{n\to\infty}(a;q)_n,
\end{equation}
with $n$ being a non-negative integer. The following identity holds:
\begin{equation}
  (a;q)_n=\frac{(a;q)_\infty}{(aq^n;q)_\infty},
\end{equation}
which allows for a straightforward generalization of the symbol to any complex number $\alpha$:
\begin{equation}
  (a;q)_\alpha=\frac{(a;q)_\infty}{(aq^\alpha;q)_\infty}.
\end{equation}
In particular, for negative integers we have that
\begin{equation}
  (a;q)_{-n}=\frac{1}{(aq^{-n};q)_n}=\prod_{j=1}^n\frac{1}{1-a q^{-j}}=\frac{(-q/a)^n\,q^{\binom{n}{2}}}{(q/a;q)_n},
\end{equation}
where $\binom{n}{2}$ is the binomial coefficient $n(n-1)/2$. 

\prop
\label{prop:harm_osc}
{\em
If we define $q$ for the simple harmonic oscillator as
\begin{equation}
  q\equiv e^{-\beta \,\Delta E}, \quad 0<q<1,
\end{equation}
we can be compactly express the occupation numbers of the system as
\begin{equation}
\label{eq:occupation_harm_1}
\begin{split}
  \langle n_k\rangle&=\sum_{i=0}^{N-1} \frac{(q;q)_N}{(q;q)_i}\,q^{k(N-i)}\\
  &=\sum_{j=1}^N(q^{N-j+1};q)_j \,q^{k j},
\end{split}
\end{equation}
or alternatively as 
\begin{equation}
  \label{eq:occupation_harm_2}
  \langle n_k\rangle=\frac{1}{(q^{N+1};q)_\infty}\left[(1;q)_{-k}\ q^{Nk}\left(N+k-\sum_{i=0}^\infty\frac{q^{i+k+1}}{1-q^{i+k+1}}\right)-\sum_{\substack{i=0\\i\neq k}}^\infty \frac{(-1)^i \,q^{\binom{i}{2}}\,q^{i(N+1)}}{(q;q)_i\ (1-q^{i-k})}\right].
\end{equation}}

Eq.~\eqref{eq:occupation_harm_2} may seem way more convoluted than Eq.~\eqref{eq:occupation_harm_1}, and it is, but all the summands in Eq.~\eqref{eq:occupation_harm_2} are weighted by powers of $q^N$, whereas in Eq.~\eqref{eq:occupation_harm_1} they are weigthed by powers of $q^k$. So for a small enough energy level $k$, in the limit of large $N$, Eq.~\eqref{eq:occupation_harm_2} has a faster convergence than Eq.~\eqref{eq:occupation_harm_1}.  

The inner sum in Eq.~\eqref{eq:occupation_harm_2} can also be expressed in terms of the q-digamma function
\begin{equation}
  \psi_q(x)=\frac{1}{\Gamma_q(x)}\,\frac{\partial}{\partial x}\Gamma_q(x),\quad 
  \Gamma_q(x)= \frac{(q;q)_{x-1}}{(1-q)^{x-1}},
\end{equation}
since $\psi_q$ satisfies the identity
\begin{equation}
  \frac{\log(1-q)+\psi_q(x)}{\log(q)}=\sum_{i=0}^\infty\frac{q^{i+x}}{1-q^{i+x}}.
\end{equation}

\begin{proof} \textit{of Prop.~\ref{prop:harm_osc}.} In order to prove Eqs.~\eqref{eq:occupation_harm_1} and \eqref{eq:occupation_harm_2}, we first prove a simple expression for the partition function of this system:
\begin{equation}
\label{eq:partition_harm_1}
  \mathcal{Z}(N;\,\textbf{1};\,1,q,\dots q^L)=\binom{N+L}{N}_q,
\end{equation}
where the $q$-binomial coefficient is
\begin{equation}
  \binom{n+m}{n}_q\equiv\frac{(q;q)_{n+m}}{(q;q)_n(q;q)_m}=\frac{(q^{n+1};q)_m}{(q;q)_m}=\frac{(q^{m+1};q)_n}{(q;q)_n}.
\end{equation}
Note that the partition function in Eq.~\eqref{eq:partition_harm_1} is exactly the generating function of integer partitions with at most $N$ parts, and each part of size at most $L$. In the limit of infinite energy levels, the partition function is then
\begin{equation}
\label{eq:partition_harm_2}
  \lim_{L\to\infty}\mathcal{Z}(N;\,\textbf{1};\,1,q,\dots q^L)=\frac{1}{(q;q)_N}.
\end{equation}
To prove Eq.~\eqref{eq:partition_harm_1}, we use Eq.~\eqref{eq:determinant_part_func}, where in this case the matrix $M_N$ is simply
\begin{equation}
  M_N=
  \begin{pmatrix}
    1 & 1 & 1 & \cdots & 1 \\
    1 & q & q^2 & \cdots & q^L \\
    1 & q^2 & q^4 & \cdots & q^{2L} \\
    \vdots & \vdots & \vdots & \ddots & \vdots \\
    1 & q^{L-1} & q^{2(L-1)} & \cdots & q^{L(L-1)}  \\
    1 & q^{N+L} & q^{2(N+L)}& \cdots & q^{L(N+L)} 
  \end{pmatrix}.
\end{equation}
This matrix, by the equispacing of the energy levels, is an ordinary Vandermonde matrix, whose determinant is very easy to calculate:
\begin{equation}
\begin{split}
  \mathcal{Z}(N;\,\textbf{1};\,1,q,\dots q^L)&=\frac{\det(M_N)}{\det(M_0)}=\prod_{0\leq i<j\leq L}\frac{q^{j+\delta_{j,L}N}-q^i}{q^j-q^i}=\prod_{i=0}^{L-1}\frac{q^{L+N}-q^i}{q^L-q^i}=\prod_{i=0}^{L-1}\frac{1-q^{L+N-i}}{1-q^{L-i}}\\
  &=\prod_{\ell=0}^{L-1}\frac{1-q^{N+\ell+1}}{1-q^{\ell+1}}=\binom{N+L}{N}_q.
\end{split}
\end{equation}

In order to prove Eqs.~\eqref{eq:occupation_harm_1} and \eqref{eq:occupation_harm_2}, we start from Eq.~\eqref{eq:occupation_number_formula} and use two different ways to estimate the partition function in the numerator. For Eq.~\eqref{eq:occupation_harm_1} we use a technique analogous to the proof of Thm.~\ref{thm:partition_function_2}, and we suppose to add another energy level $E$, with degeneracy 1, different from all the other energy levels of the harmonic oscillator. Then we define the variable $x\equiv e^{\beta E}$, and study the limit $x\to q^{-k}$ of the partition function with $N-1$ particles. In this way we obtain the correct partition function in the numerator of Eq.~\eqref{eq:occupation_number_formula}, where the energy level $E_k$ has degeneracy 2. This method has the advantage that the partition function, before the limit $x\to q^{-k}$, describes energy levels all with degeneracy 1, hence we can apply the simpler formula in Eq.~\eqref{eq:partition_function_degeneracies_1}. We then have that
\begin{equation}
\begin{split}
  &\lim_{L\to\infty}\mathcal{Z}(N-1;\,\underset{k-1}{\underbrace{1,\,.\,.\,.\,  1}},2,\underset{L-k+1}{\underbrace{1,\, .\,.\,.\, 1}};\,1,q,\dots q^L)\\
  &\quad =\lim_{L\to\infty}\ \lim_{x\to q^{-k}}\left(\sum_{i=0}^L\frac{q^{i(N-1)}}{\left(\prod\limits_{j=0}^{i-1}(1-q^{j-i})\right)\left(\prod\limits_{j=i+1}^{L}(1-q^{j-i})\right)(1-x^{-1}q^{-i})}+\frac{x^{-N+1}}{\prod\limits_{j=0}^L (1-xq^j)}\right)\\
  &\quad=\lim_{L\to\infty}\ \lim_{x\to q^{-k}}\left(\sum_{i=0}^L\frac{q^{i(N-1)}}{(q^{-i};q)_i\,(q;q)_{L-i}\,(1-x^{-1}q^{-i})}+\frac{x^{-N+1}}{(x;q)_{L+1}}\right)\\
  &\quad=\lim_{x\to q^{-k}}\left(-\frac{x}{(q;q)_{\infty}}\sum_{i=0}^\infty\frac{q^{iN}}{(q^{-i};q)_i\,(1-xq^i)}+\frac{x^{-N+1}}{(x;q)_{\infty}}\right)\\
  &\quad=\lim_{x\to q^{-k}}\left(-\frac{x}{(q;q)_{\infty}}\sum_{i=0}^\infty\frac{(-1)^i\, q^{\binom{i}{2}}\,q^{i(N+1)}}{(q;q)_i\,(1-xq^i)}+\frac{x^{-N+1}}{(x;q)_{\infty}}\right)\\
  &\quad=\lim_{x\to q^{-k}}\left(-\frac{x}{(1-x)\,(q;q)_{\infty}}\sum_{i=0}^\infty\frac{(-1)^i \,q^{\binom{i}{2}}\,q^{i(N+1)}\,(x;q)_i}{(q;q)_i\,(xq;q)_i}+\frac{x^{-N+1}}{(x;q)_{\infty}}\right)\\
  &\quad=\lim_{x\to q^{-k}}\left(-\frac{x}{(1-x)\,(q;q)_{\infty}}\,{}_1\phi_1\hspace{-0.8mm}\left(x;\,xq;\,q;\,q^{N+1}\right)+\frac{x^{-N+1}}{(x;q)_{\infty}}\right),
\end{split}
\end{equation}
where in the last line we introduced the basic hypergeometric series $_r\phi_s$ (see \cite{Gasper_Rahman_2004}):
\begin{equation}
  _r\phi_s(a_1,\dots a_r;\,b_1,\dots b_s;\,q;\,x)=\sum_{j=0}^\infty\frac{(a_1;q)_j\dots (a_r;q)_j}{ (b_1;q)_j\dots (b_s;q)_j(q;q)_j}\left((-1)^jq^{\binom{j}{2}} \right)^{1+s-r} x^j.
\end{equation}
The convenience of introducing this series is that it involves a number of known identities and transformation properties. For our purposes, we need the following limit case of a Heine transformation (see e.g.~\cite{Gasper_Rahman_2004, koelink2018qspecialfunctionsbasichypergeometric}):
\begin{equation}
  {}_1\phi_1(a;\,c;\,q;\,z)=\frac{(a;q)_\infty (z;q)_\infty}{(c;q)_\infty}\,{}_2\phi_1(c/a,0;\,z;\,q;\,a),
\end{equation}
which transform the expression as
\begin{equation}
\begin{split}
  &\lim_{L\to\infty}\mathcal{Z}(N-1;\,\underset{k-1}{\underbrace{1,\,.\,.\,.\,  1}},2,\underset{L-k+1}{\underbrace{1,\, .\,.\,.\, 1}};\,1,q,\dots q^L)\\
  &\quad=\lim_{x\to q^{-k}}x^{-N+1}\left(\frac{1}{(x;q)_{\infty}}-\frac{x^N}{(q;q)_N}\,{}_2\phi_1\hspace{-0.8mm} \left(q,0;\,q^{N+1};\,q;\,x\right)\right)\\
  &\quad=\lim_{x\to q^{-k}}x^{-N+1}\left(\sum_{\ell=0}^\infty \frac{x^\ell}{(q;q)_\ell}-\frac{x^N}{(q;q)_N}\,\sum_{\ell=0}^\infty \frac{x^\ell}{(q^{N+1};q)_\ell}\right)\\
  &\quad=\lim_{x\to q^{-k}}x^{-N+1}\left(\sum_{\ell=0}^\infty \frac{x^\ell}{(q;q)_\ell}-\sum_{\ell=0}^\infty \frac{x^{N+\ell}}{(q;q)_{N+\ell}}\right)\\
  &\quad=\lim_{x\to q^{-k}}x^{-N+1}\sum_{\ell=0}^{N-1} \frac{x^\ell}{(q;q)_\ell}\\
  &\quad=q^{k(N-1)}\sum_{\ell=0}^{N-1} \frac{q^{-k\ell}}{(q;q)_\ell},\\
\end{split}
\end{equation}
where in the proof of this we used the identity 
\begin{equation}
  \frac{1}{(x;q)_\infty}=\sum_{\ell=0}^\infty\frac{x^\ell}{(q;q)_\ell}.
\end{equation}
Now it is immediate to establish Eq.~\eqref{eq:occupation_harm_1}, by combining the previous result with Eqs.~\eqref{eq:occupation_number_formula} and \eqref{eq:partition_harm_2}.

Instead, in order to establish Eq.~\eqref{eq:occupation_harm_2}, we can directly use Eq.~\eqref{eq:partition_function_2} to evaluate the numerator in Eq.~\eqref{eq:occupation_number_formula}. Indeed, we have that
\begin{equation}
\begin{split}
  &\lim_{L\to\infty}\mathcal{Z}(N-1;\,\underset{k-1}{\underbrace{1,\,.\,.\,.\,  1}},2,\underset{L-k+1}{\underbrace{1,\, .\,.\,.\, 1}};\,1,q,\dots q^L)\\
  &\quad=\lim_{L\to\infty} \left[\sum_{\substack{i=0\\i\neq k}}^L\ F_D^{(L-1)}\left(0;\,\textbf{g}_{(i)};\,-N+1;\,\frac{\textbf{z}_{(i)}}{\textbf{z}_{(i)}-1}\right)\left[\prod(1-\textbf{z}_{(i)})^{-\textbf{g}_{(i)}}\right]\,z_i^{N-1}\right.\\
  &\hspace{2cm}\left.\vphantom{\sum_{\substack{1//2}}}+N\ F_D^{(L-1)}\left(-1;\,\textbf{1};\,-N;\,\frac{\textbf{z}_{(k)}}{\textbf{z}_{(k)}-1}\right)\left[\prod(1-\textbf{z}_{(k)})^{-1}\right]\,z_k^{N-1}\right]\\
  &\quad=\sum_{\substack{i=0\\i\neq k}}^\infty\frac{q^{i(N-1)}}{\left(1-q^{k-i}\right)^2\prod\limits_{\substack{j=0\\j\neq i,k}}^\infty \left(1-q^{j-i}\right)}+\left(N+ \sum\limits_{\substack{i=0\\ i\neq k}}^\infty\frac{1}{1-q^{k-i}}\right)\frac{q^{k(N-1)}}{\prod\limits_{\substack{j=0\\j\neq k}}^\infty(1-q^{j-k})},
\end{split}
\end{equation}
where we used the identities
\begin{equation}
  F_D^{(n)}(0;\textbf{b};c;\textbf{x})=1,\quad F_D^{(n)}(-1;\textbf{b};c;\textbf{x})=1-\frac{\textbf{b}\cdot\textbf{x}}{c}.
\end{equation}
Then we have that
\begin{equation}
\begin{split}
  &\lim_{L\to\infty}\mathcal{Z}(N-1;\,\underset{k-1}{\underbrace{1,\,.\,.\,.\,  1}},2,\underset{L-k+1}{\underbrace{1,\, .\,.\,.\, 1}};\,1,q,\dots q^L)\\
  &\quad=\frac{1}{(q;q)_\infty}\left[\sum_{\substack{i=0\\i\neq k}}^\infty\frac{q^{i(N-1)}}{(q^{-i};q)_i\, \left(1-q^{k-i}\right)}+\left(N+ \sum\limits_{\substack{i=0\\ i\neq k}}^\infty\frac{1}{1-q^{k-i}}\right)\frac{q^{k(N-1)}}{(q^{-k};q)_k}\right]\\
  &\quad=\frac{q^{-k}}{(q;q)_\infty}\left[-\sum_{\substack{i=0\\i\neq k}}^\infty\frac{(-1)^i \,q^{\binom{i}{2}} \,q^{i(N+1)}}{(q;q)_i\, \left(1-q^{i-k}\right)}+\left(N+ \sum\limits_{\substack{i=0\\ i\neq k}}^\infty\frac{1}{1-q^{k-i}}\right)q^{Nk}\,(1;q)_{-k}\right].
\end{split}
\end{equation}
We can manipulate the inner sum as such
\begin{equation}
\begin{split}
  \sum\limits_{\substack{i=0\\ i\neq k}}^\infty\frac{1}{1-q^{k-i}}&=\sum_{i=0}^{k-1}\frac{1}{1-q^{k-i}}+\sum_{i=k+1}^\infty\frac{1}{1-q^{k-i}}=\sum_{j=1}^k\frac{1}{1-q^j}+\sum_{j=1}^\infty\frac{1}{1-q^{-j}}\\
  &=\sum_{j=1}^k\left(1+\frac{q^j}{1-q^j}\right)-\sum_{j=1}^\infty\frac{q^j}{1-q^j}=k-\sum_{j=k+1}^\infty \frac{q^j}{1-q^j}=k-\sum_{n=0}^\infty \frac{q^{n+k+1}}{1-q^{n+k+1}}\\
  &=k-\frac{\log(1-q)+\psi_q(k+1)}{\log(q)}.
\end{split}
\end{equation}
These results, combined with Eqs.~\eqref{eq:occupation_number_formula} and \eqref{eq:partition_harm_2}, immediately imply Eq.~\eqref{eq:occupation_harm_2}. 
\end{proof}

\section{Conclusions}

In the present work, we derived several interesting relations about a canonical system of non-interacting bosons.

In Sec.~\ref{sec:partition_func}, we presented formulas to express the partition function of the system in terms of Lauricella $F_D$ functions, as summarised in Thms.~\ref{thm:partition_function_1} and \ref{thm:partition_function_2}. Using the Lauricella functions to express the partition function, as compared to using Eq.~\eqref{eq:def_partition_function_1}, has the advantage that these objects obey several functional, differential and integral equations, which considerably simplify the analysis of the properties of the system.

In Sec.~\ref{sec:alternative_reps}, we gave some alternative formulations to the partition function. The Lauricella function $F_D$ can be rewritten as a Carlson $R$-function, which in turn gives rise to recursion relations that compute efficiently the partition function. In particular, we want to remark the two novel recursion relations presented in Prop.~\ref{prop:iterative_formulas}, and the ``duality'' between them. Loosely speaking, the first one iterates over the number of particles $N$, whereas the second one iterates over the number of energy levels $L'$, weighted with their degeneracy. This fact gives us two different and complementary formulas that can reliably and efficiently calculate the partition function in two different regimes, whether $N$ is small, or $L'$ is small. 

Additionally in Sec.~\ref{sec:alternative_reps}, we discussed the representation of the partition function as a determinant of a generalized confluent Vandermonde matrix, as in Prop.~\ref{prop:matrix_det}. This representation stems from the fact that the partition function in Eq.~\eqref{eq:def_partition_function_1} is really just a Schur polynomial, for which there exists a similar representation in terms of determinants. This is just the Weyl character formula in disguise, which is not a coincidence that it can be used to calculate the partition function of a system, as explored in other physical contexts, e.g.~in \cite{Stone:1988fu,Bianchi:2006ti, Murthy:2025ioh}.

In Sec.~\ref{sec:corr_funcs}, we explored some ways in which to efficiently write the occupation numbers of the energy levels and their variance, Prop.~\ref{prop:occupation_numbers}, as well as a general formula for higher order correlation functions, Prop.~\ref{prop:correlation_funcs}. These results stem mainly from Thm.~\ref{thm:partition_function_1}, and can be found also in \cite{PhysRevResearch.2.043206} (as well as a generalisation for fermions). The main point is that correlation functions can be expressed as ratios of partition functions with different parameters, which in turn can be calculated efficiently with the aforementioned recursion relations.

In Sec.~\ref{sec:limits}, we used Thm.~\ref{thm:partition_function_2} to calculate several interesting physical limits of the statistics. As a check, we were able to reproduce in Prop.~\ref{prop:many_particles} the grand-canonical Bose-Einstein statistics in the limit of $N\to\infty$, where we identify the chemical potential $\mu$ with the energy level of the ground state $E_1$. Instead, by expanding asymptotically at $N\to\infty$, we were able to calculate the corrections to the grand-canonical Bose-Einstein statistics. In particular, in the case where the ground state is degenerate, we obtained a very simple universal formula for the $1/N$ corrections in Eq.~\eqref{eq:first_correction}. In the case where the ground state in non-degenerate, the first corrections are exponentially suppressed, in Eq.~\eqref{eq:exp_suppr}. The limits of high and low temperature were also explored, where we obtained the familiar results of equipartition of energy in the first case, Prop.~\ref{prop:high_temp}, and Bose-Einstein condensation in the second, Prop.~\ref{prop:low_temp}. In particular in Eq.~\eqref{eq:be_condens}, we remarked the role of the degeneracy of the ground state, which plays a role in the coefficient in front of the exponential factor. Similarly to the $1/N$ corrections above, in the limit of $N\to\infty$ the information about the degeneracy of the ground state is lost, so this is a distinguishing feature of the canonical system.

Finally, in Sec.~\ref{sec:harm_osc} we applied the formalism to describe a non-interacting bosons in a 1D harmonic trap. This system is simple enough because of the non-degeneracy and equispacing of the energy levels, so it is suited for the formalism of $q$-calculus. We obtained a very compact form for the partition function of the system, Eq.~\eqref{eq:partition_harm_2}, and some simple formulas for the occupation numbers, Prop.~\ref{prop:harm_osc}.

On a more critical level, the approach here presented has two main shortcomings. The first one is that the solutions here presented for the partition function are quite a convoluted mess of parameters and multivariable functions, and cannot seem to be expressed in simpler terms. To this rule there are some important exceptions, for example when the degeneracies are 1, see Eq.~\eqref{eq:partition_function_degeneracies_1}, or even simpler when the levels are additionally equispaced, see Eq.~\eqref{eq:partition_harm_1}. Moreover, simple expressions for the partition function can be achieved in special limits of the parameters, see the discussion of the propositions in Sec.~\ref{sec:limits}. In the general case though, a simple expression of the partition function seems out of reach, and is probably not even possible. Compared to the grand-canonical case, the canonical partition function seems much more intrinsically contrived.

The second, and more impactful, shortcoming of the present results is the relative lack of flexibility of them. For example, it is not clear from the present discussion how to rigorously generalize our findings for infinitely many energy levels, especially for a continuum of energy levels. Another critical point is the fact that all the discussion is crucially based around the assumption that the bosons are not interacting, and it is not at all clear if such a structure of the partition function may be found in the case of interacting bosons. 

In this work we focused on bosons, but one may wonder what happens if we try to extend the results to fermions. From the identity
\begin{equation}
  \binom{g_i}{n_i}=(-1)^{n_i}\,\binom{n_i-g_i-1}{n_i},
\end{equation}
we can quickly prove the following relation between the canonical partition functions of bosons and fermions:
\begin{equation}
  \mathcal{Z}^{\rm (f)}(N;\,\textbf{g};\,\textbf{z})\equiv\sum_{\substack{n_1,\,\dots\,n_{L}\geq0\\n_1+\cdots+n_{L}=N}}\ \prod_{i=1}^{L}\binom{g_i}{n_i}\,z_i^{n_i}=\sum_{\substack{n_1,\,\dots\,n_{L}\geq0\\n_1+\cdots+n_{L}=N}}\ \prod_{i=1}^{L}\binom{n_i-g_i-1}{n_i}\,(-z_i)^{n_i}=\mathcal{Z}^{\rm (b)}(N;\,-\textbf{g};\,-\textbf{z}).
\end{equation}
Thus, through inversion of the degeneracies $\textbf{g}$ and the Boltzmann factors $\textbf{z}$ we can map back and forth between a boson system and a fermion system. Under this observation, one might expect the results here presented to straightforwardly generalize to fermions, but the reality is that only ``half'' of the formulas in this work can be extended to this other system. For example, Thm.~\ref{thm:partition_function_1} is well suited for this inversion, and therefore also all the results that stem from it can be adapted for fermions, such as Eqs.~\eqref{eq:iterative_part_func} and \eqref{eq:iterative_part_func_2}, as well as the whole Sec.~\ref{sec:corr_funcs} (see \cite{PhysRevResearch.2.043206} for a more complete discussion). On the other hand, Thm.~\ref{thm:partition_function_2} does not seem to be easily suited for the desired inversion, and therefore all the results that stem from it do not apply directly to fermions, such as Eq.~\eqref{eq:iterative_part_func_dual} and the whole discussion in Sec.~\ref{sec:limits}. It seems like for the boson system there is this ``duality'' between number of particles $N$ and number of energy levels, as one can immediately see from the interplay between Thms.~\ref{thm:partition_function_1} and \ref{thm:partition_function_2}, and more explicitly in Prop.~\ref{prop:iterative_formulas}. The interplay between these two descriptions constitutes a generalization of the Weyl character formula as presented in Eq.~\eqref{eq:partition_function_degeneracies_1} for higher degeneracies of the energy levels. Seeing it from another angle, Thm.~\ref{thm:partition_function_2} shows how it is fruitful in this boson system to study the functional dependence of the partition function with respect to the degeneracies, with the disadvantage that this dependence makes sense only for positive values of these parameters, hence it is not suited for the fermionic inversion.


Probably, for a more flexible method of practical computation of the statistics of this system, other classical methods, like the Darwin-Fowler method, are still superior to the present approach, at least in some special asymptotic limit. 
Nevertheless, we think that the present work could be seen as an interesting theoretical framework in which to study the thermodynamics and the combinatorial aspects of this system. 

\section*{Acknowledgments}

The work of T.A.~is supported by a doctoral studentship of the Science and Technology Facilities Council
(training grant No. ST/Y509620/1, project ref. 2917813).

\bibliography{references}

\end{document}